\documentclass[11pt]{article}

\usepackage[T1]{fontenc}
\usepackage{lmodern}
\usepackage[margin=1in]{geometry}
\usepackage{amsmath,amssymb,amsthm}
\usepackage[hidelinks]{hyperref}

\newtheorem{theorem}{Theorem}[section]
\newtheorem{proposition}[theorem]{Proposition}
\newtheorem{corollary}[theorem]{Corollary}

\newcommand{\E}{\mathbb{E}}
\newcommand{\Prob}{\mathbb{P}}
\newcommand{\N}{\mathbb{N}}
\newcommand{\Z}{\mathbb{Z}}
\newcommand{\R}{\mathbb{R}}
\newcommand{\F}{\mathcal{F}}
\DeclareMathOperator{\Cov}{Cov}
\DeclareMathOperator{\Var}{Var}
\DeclareMathOperator{\Pois}{Pois}

\title{Limit Theorems for
Discrete-Time Nonlinear Marked Hawkes Processes}
\author{%
  Zailei Cheng\thanks{\href{mailto:zaileicheng@hotmail.com}{\nolinkurl{zaileicheng@hotmail.com}}}
  \qquad
  Haixu Wang\thanks{Corresponding author.
    \href{mailto:hwang@math.fsu.edu}{\nolinkurl{hwang@math.fsu.edu}}}\\[0.4em]
  \normalsize Florida State University}
\hypersetup{pdfauthor={Zailei Cheng and Haixu Wang}}
\date{}

\begin{document}
\maketitle

\begin{abstract}
We study the cumulative count and cumulative mark of a
discrete-time compound Poisson process whose rate is a nonlinear
function of weighted past marks. A Lipschitz contraction, a summable
kernel and a finite second mark moment give an almost sure law of
large numbers and a joint functional central limit theorem in
stationarity and from an empty history. We identify an accumulated
kernel-tail condition for stationary-mean centering and classify
the covariance rank. For rates bounded above and away from zero,
one positive exponential mark moment gives a process-level and a
count large deviation principle and a joint moderate deviation
principle with actual-mean centering. Exponential mark moments of
all positive orders give a joint large deviation principle and a
finite limiting log moment generating function. The Gaussian and moderate limits are governed by
the same stationary covariance. We compute
it in the affine model and compute joint deviation rates in a
two-state nonlinear model.
\end{abstract}

\section{Introduction}
\label{sec:intro}

A continuous-time Hawkes process models events whose occurrence
changes the conditional rate of later events. In the classical
model, each past event contributes a kernel evaluated at the time
elapsed since that event~\cite{Hawkes1971}. A nonlinear intensity
function can limit the effect of a large accumulated excitation.
Marks can change how strongly an event influences future rates.
Limit theorems describe how these interactions affect cumulative
counts and marks over long observation periods. 

Because of the self- and mutually exciting property, the Hawkes process exhibits clustering effect which makes it an ideal candidate in various applications. The applications of Hawkes processes include but not limited to modeling earthquake and aftershock
sequences~\cite{Ogata1988}, high-frequency asset price
movements~\cite{BacryEtAl2013}, and correlations in neuronal spike
trains~\cite{KruminEtAl2010}.

For continuous-time linear Hawkes processes, Bordenave and
Torrisi~\cite{BordenaveTorrisi2007} obtained large deviations
using the Poisson cluster representation, 
Karim et al. \cite{Karim2025} extended it to the multivariate
case
and Karabash and
Zhu~\cite{KarabashZhu2015} proved large deviation and central
limit theorems for the marked linear model. 
Horst and Xu~\cite{HorstXu2026} studied
centering effects for linear processes with an empty history.
Zhu~\cite{Zhu2013Moderate}
established moderate deviations in the linear univariate case,
and Yao~\cite{Yao2018} treated the multivariate linear case.
For nonlinear processes, Zhu~\cite{Zhu2013}
proved a functional central limit theorem. 
Zhu~\cite{Zhu2015Markovian} studied large
deviations using Markov representations and kernel approximation,
and Zhu~\cite{Zhu2014} proved a process-level large deviation
principle with an entropy rate. Wang and Zhu~\cite{WangZhu2026}
proved a continuous-time sample-path moderate deviation principle
using a Poisson corrector and concentration of quadratic variation.

In applications, event counts and aggregate marks are often observed
for fixed intervals, such as daily trades and their total volume.
A discrete-time model works directly with those observations and
has a conditional likelihood for each period. A Poisson count can
record several events in one period, and lag weights can represent
feedback over arbitrarily many periods. Here a nonlinear function
of past aggregate marks determines the next Poisson rate, and its
current events carry independent positive marks. The time step
stays fixed in our asymptotic results. Huang and
Khabou~\cite{HuangKhabou2023} and Khabou and
Coutin~\cite{KhabouCoutin2026} studied related discrete
approximations as the time step shrinks.

Discrete-time precedents include the affine marked model of
Wang~\cite{Wang2022,Wang2023}, the precise deviation results of
Wang and He~\cite{WangHe2026}, and the Bernoulli models studied
by Seol~\cite{Seol2015} and Sarma and Selvamuthu~\cite{SarmaSelvamuthu2026}.
Related work on Poisson autoregression includes geometric
ergodicity and likelihood inference~\cite{FokianosRahbekTjostheim2009},
absolute regularity under contraction~\cite{Neumann2011}, and
compound Poisson conditional distributions in
INGARCH~\cite{GoncalvesMendesLopesSilva2015}. Doukhan and
Wintenberger~\cite{DoukhanWintenberger2008} developed limit theorems
for chains with infinite memory. Kirchner and
Torrisi~\cite{KirchnerTorrisi2026} established stability and
convergence to equilibrium for nonlinear marked Poisson autoregression.

\paragraph{Contributions.}
The affine limit theory and the stability results for nonlinear
autoregressions leave open the joint fluctuations of counts and
marks under nonlinear feedback. We prove a strong law of large numbers and a joint
functional central limit theorem under a summable kernel and a
finite second mark moment, in stationarity and from an empty history.
For the latter initialization we give a tail criterion for using
the stationary mean and prove its necessity when the intensity
function has a uniform positive lower slope. For bounded positive
rates, we establish process-level and count large deviations and a joint
moderate deviation principle under one positive exponential mark
moment. Exponential moments of every positive order allow us to
contract the process-level result to joint count and mark large
deviations.

The technical challenge is to control the infinite past at both
Gaussian and exponential scales. Resampling one Poisson innovation
gives summable projections of the joint counts and marks. A
finite-horizon comparison then controls the martingale error at
moderate scales with only a summable kernel. For large deviations,
we truncate the history and the count in the conditional
likelihood and bound the discarded terms separately. The
process-level principle in turn provides exponential concentration
of the predictable covariance needed in the moderate deviation proof.

\paragraph{Organization}
Section~\ref{sec:results} introduces the model and Poisson coupling,
states the limit theorems, and gives the affine and saturating examples.
Section~\ref{sec:conclusion} summarizes the results and the main proof
ideas. Section~\ref{sec:proofs} presents the proofs.

\paragraph{Notation}
We use \(\lVert\cdot\rVert\) for the Euclidean norm of a vector
and the Frobenius norm of a matrix. For \(p\ge1\) write
\(\lVert V\rVert_p=(\E\lVert V\rVert^p)^{1/p}\).
Covariances are \(\Cov(U,V)=\E[(U-\E U)(V-\E V)^\top]\).
We equip \(D([0,1],\R^2)\) with the Skorokhod \(J_1\) topology.
Write \(H(P\mid Q)\) for relative entropy, with value \(+\infty\)
unless \(P\) is absolutely continuous with respect to \(Q\).
For a Polish space \(E\), let \(\mathcal P_{\mathrm s}(E^\Z)\)
be the shift-invariant probability laws on \(E^\Z\) in the
weak topology. We use LDP and MDP for the large and moderate
deviation principles.

\begin{samepage}
Following Dembo and
Zeitouni~\cite[Section~1.2]{DemboZeitouni2010}, a sequence
\((W_n)\) of random elements in a topological space \(\mathcal X\)
satisfies an LDP with speed \(s_n\to\infty\) and rate function \(I\)
if \(I:\mathcal X\to[0,\infty]\) is lower semicontinuous and
\begin{align*}
  \liminf_{n\to\infty}\frac{1}{s_n}\log\Prob(W_n\in O)
    &\ge -\inf_{x\in O} I(x) && \text{for every open set }O,\\
  \limsup_{n\to\infty}\frac{1}{s_n}\log\Prob(W_n\in F)
    &\le -\inf_{x\in F} I(x) && \text{for every closed set }F.
\end{align*}
The rate function is good if \(\{x:I(x)\le c\}\) is compact
for every finite \(c\). In Euclidean space, compactness means
that these sets are closed and bounded.
\end{samepage}

\section{Main results}
\label{sec:results}

\subsection{Model and Poisson representation}
\label{sec:model}

Let \(q\) be a probability measure on \((0,\infty)\) and let
\[
  m=\int_{(0,\infty)} \ell\,q(\mathrm{d}\ell),
  \qquad
  m_2=\int_{(0,\infty)} \ell^2\,q(\mathrm{d}\ell)<\infty,
  \qquad
  v=m_2-m^2 .
\]
Let \((\alpha_j)_{j\in\mathbb N}\) be nonnegative with
\(A=\sum_{j=1}^{\infty}\alpha_j<\infty\).
Let the intensity function \(\phi:[0,\infty)\to[0,\infty)\) be
\(K\)-Lipschitz, and assume
\begin{equation}
  \rho=KmA<1 .
  \label{eq:contraction}
\end{equation}
Let \(a=\phi(0)\), \(Y_t=(Z_t,X_t)^\top\), and
\(\mathcal H_{t-1}=\sigma(Y_s:s<t)\). The discrete-time nonlinear marked Hawkes process
\((Y_t)_{t\in\Z}\) has the transition law
\begin{equation}
  \lambda_t=\phi\left(\sum_{j=1}^{\infty}\alpha_j X_{t-j}\right),
  \qquad
  Z_t\mid\mathcal H_{t-1}\sim\Pois(\lambda_t),
  \qquad
  X_t=\sum_{i=1}^{Z_t}\ell_{t,i}.
  \label{eq:model}
\end{equation}
Conditionally on the history and on \(Z_t\), the marks
\(\ell_{t,1},\ldots,\ell_{t,Z_t}\) are independent with law \(q\).
Define \(S_n=(N_n,L_n)^\top=\sum_{t=1}^n Y_t\)
for \(n\in\mathbb{N}_0\), with \(S_0=0\).
The empty-history recursion has \(Y_t=0\) for \(t\le0\).
For \(\lambda\ge0\), let \(P_\lambda\) be the law on
\(E=\N_0\times[0,\infty)\) of the count and aggregate mark
at fixed rate \(\lambda\).

Let \((\Pi_t)_{t\in\mathbb Z}\) be independent Poisson random measures on
\((0,\infty)^2\) with intensity \(\mathrm{d}u\,q(\mathrm{d}\ell)\), and let
\(\F_t=\sigma(\Pi_s:s\le t)\). For a finite nonnegative
\(\F_{t-1}\)-measurable threshold \(h\), define
\begin{equation}
  Z_t(h)=\int_{(0,h]\times(0,\infty)}\Pi_t(\mathrm{d}u,\mathrm{d}\ell),
  \qquad
  X_t(h)=\int_{(0,h]\times(0,\infty)}
             \ell\,\Pi_t(\mathrm{d}u,\mathrm{d}\ell).
  \label{eq:poisson}
\end{equation}
The first integral counts the Poisson points below the threshold
and the second sums their marks. Conditionally on \(\F_{t-1}\),
the strip has total intensity \(h\), and given the count its marks are
independent with law \(q\). Taking \(h=\lambda_t\) gives
\(Y_t=(Z_t(\lambda_t),X_t(\lambda_t))^\top\) with the transition law
in \eqref{eq:model}. For a general threshold the conditional means
are \(h\) and \(mh\). Conditioning on \(Z_t(h)\) and using the
conditional variance formula gives
\begin{equation}
  \Var(Z_t(h)\mid\F_{t-1})=h,
  \qquad
  \Var(X_t(h)\mid\F_{t-1})=vh+m^2h=m_2h .
  \label{eq:moments}
\end{equation}
The same Poisson measure can be used to compare two thresholds
\(h,h'\) that are measurable with respect to the past. The corresponding
differences in \eqref{eq:poisson} come from points between the thresholds.
Since the marks are positive, the conditional mean absolute
differences are
\begin{equation}
  \E[|Z_t(h)-Z_t(h')|\mid\F_{t-1}]=|h-h'|,
  \qquad
  \E[|X_t(h)-X_t(h')|\mid\F_{t-1}]=m|h-h'|.
  \label{eq:strip}
\end{equation}
These identities also hold when the past is enlarged by random variables
independent of \(\Pi_t\).

Let \(b_j=Km\alpha_j\) for \(j\ge1\) and \(b_0=0\).
For two histories coupled through the same Poisson innovations,
the Lipschitz bound for \(\phi\) and \eqref{eq:strip} show that
a mark discrepancy at lag \(j\) contributes at most \(b_j\) times
its size to the expected absolute discrepancy in the current
aggregate mark. Thus \(\rho=\sum_{j\ge1}b_j<1\) makes the
recursion for the expected discrepancies contractive. This bound
is sharp for an affine intensity function \(\phi(x)=a+Kx\)
with \(a>0\). Indeed, any stationary solution with finite mean
rate \(\mu\) then satisfies \(\mu=a+KmA\mu\).

For convolution on \(\N_0\), define
\begin{equation}
 R_k=\sum_{r\ge0}(b^{*r})_k,\qquad
 b^{*0}_k=\mathbf 1_{\{k=0\}},\qquad
 \sum_{k\ge0}R_k=\frac{1}{1-\rho}.
 \label{eq:resolvent}
\end{equation}
The sum of the coefficients of a convolution of two nonnegative
sequences is the product of their sums. Thus
\(\sum_{k\ge0}(b^{*r})_k=\rho^r\), and Tonelli's theorem gives
\(\sum_{k\ge0}R_k=\sum_{r\ge0}\rho^r=1/(1-\rho)\).
In particular \(R_0=1\) and
\(R_k=\sum_{j=1}^k b_jR_{k-j}\) for \(k\ge1\).

The coefficients of the resolvent control how differences between two
histories propagate. The same Poisson construction provides a stationary
solution and an affine bound on its moments.

\begin{proposition}
\label{prop:stationary}
Equation~\eqref{eq:model} has a stationary ergodic law \(\pi\),
unique among integrable stationary laws, with \(\E_\pi\lVert Y_0\rVert^2<\infty\).
Under common Poisson innovations, the stationary and empty-history
processes are dominated coordinatewise by the stationary process
with affine intensity function \(x\mapsto a+Kx\).

For two histories \(x=(x_1,x_2,\ldots)\), \(x'=(x'_1,x'_2,\ldots)\)
of aggregate marks at times \(0,-1,\ldots\), independent of the future
innovations, couple their futures using the same Poisson measures.
If the histories have uniformly bounded first moments or are
deterministic with finite past contributions to each future input,
then
\begin{equation}
 d_k\le\sum_{i=1}^k R_{k-i}\sum_{j\ge1}
               b_{i+j-1}\E|x_j-x'_j|,\qquad
 d_k=\E|X_k-X'_k|,\qquad k\ge1 .
 \label{eq:response}
\end{equation}
The expected absolute count discrepancy at time \(k\) is \(d_k/m\).
The same bounds apply conditionally on the given histories.
\end{proposition}

The subscript \(\pi\) denotes the stationary process, and the
subscript \(\varnothing\) denotes the process started from an
empty history (\(Y_t=0\) for \(t\le0\)). We write
\(\Prob_\star\) and \(\E_\star\) when a statement applies to either
choice of \(\star\in\{\pi,\varnothing\}\). Set
\(\mu=\E_\pi\lambda_0\) and \(\theta=(\mu,m\mu)^\top\).

\subsection{Laws of large numbers and Gaussian fluctuations}
\label{sec:fluctuations}

The long-run mean and the Gaussian fluctuations of the count and mark
sums are the same under both initializations when each sum is centered
by its own mean in the fluctuation limit.

\begin{theorem}
\label{thm:limit}
For either initialization, \(S_n/n\to\theta\) almost surely and
\begin{equation}
 \left(\frac{S_{\lfloor ns\rfloor}-\E_\star S_{\lfloor ns\rfloor}}{\sqrt n}
        \right)_{0\le s\le1}
 \Rightarrow \big(\Sigma^{1/2}B(s)\big)_{0\le s\le1},
 \qquad
 \Sigma=\sum_{k\in\Z}\Cov_\pi(Y_0,Y_k).
 \label{eq:fclt}
\end{equation}
Here \(B\) is standard two-dimensional Brownian motion. The covariance
series is absolutely convergent and \(\Sigma\) is nonnegative definite.
In stationarity, \(\E_\pi S_h=h\theta\).
\end{theorem}

To use the stationary mean for a process started from an empty history,
we bound the cumulative effect of the missing past.

\begin{proposition}
\label{prop:empty}
Under the common-innovation coupling of Proposition~\ref{prop:stationary},
write \(S_h^\pi\) and \(S_h^\varnothing\) for the two partial sums.
For every \(n\ge1\),
\begin{equation}
 \E\max_{0\le h\le n}\lVert S_h^\pi-S_h^\varnothing\rVert
 \le \frac{(1+m)\mu Km}{1-\rho}\,B_n,\qquad
 B_n=\sum_{t=1}^n\sum_{j\ge t}\alpha_j
     =\sum_{j\ge1}(j\wedge n)\alpha_j .
 \label{eq:empty-bound}
\end{equation}
From an empty history, \eqref{eq:fclt} holds with
\(\lfloor ns\rfloor\theta\) in place of the actual mean when
\(B_n=o(\sqrt n)\). If \(a>0\) and for some \(\ell_*>0\)
\begin{equation}
 \phi(y)-\phi(x)\ge\ell_*(y-x),\qquad 0\le x\le y,
 \label{eq:lower-slope}
\end{equation}
then \(B_n=o(\sqrt n)\) is also necessary for the same Brownian limit
under stationary-mean centering.
\end{proposition}

A sufficient condition for \(B_n=o(\sqrt n)\) is
\(\sum_{j\ge1}\sqrt j\,\alpha_j<\infty\), by dominated convergence theorem
using \((j\wedge n)/\sqrt n\le\sqrt j\). In particular it holds
when \(\alpha_j=O(j^{-1-\beta})\) for any \(\beta>1/2\).
The tail criterion also allows \(\alpha_j\) proportional to
\((1+j)^{-3/2}/\log(2+j)\). In this case \(B_n=O(\sqrt n/\log n)\),
although the half-moment sum diverges.

The next proposition identifies when the count and mark have two
directions of fluctuation and when they fluctuate along a single line.

\begin{proposition}
\label{prop:rank}
If \(a=0\), both processes are identically zero. If \(a>0\) and
\(v>0\), then \(\Sigma\) is positive definite. If \(a>0\) and \(v=0\),
it has rank one with range \(\operatorname{span}\{(1,m)^\top\}\).
\end{proposition}

\subsection{Process-level and joint large deviations}
\label{sec:large}

For the large and moderate deviation results we impose
\begin{equation}
 0<\lambda_-\le\phi(x)\le\lambda_+<\infty\quad(x\ge0),
 \qquad M_q(s_*)<\infty\quad\text{for some }s_*>0,
 \label{eq:deviation-assumptions}
\end{equation}
where \(M_q(s)=\int_{(0,\infty)}e^{s\ell}\,q(\mathrm d\ell)\)
may be infinite away from the origin. The joint large deviations of
the count and mark below require the stronger condition
\(M_q(s)<\infty\) for every \(s>0\). The count alone has
exponential moments of every positive order under the Poisson
envelope, so its LDP needs only \eqref{eq:deviation-assumptions}.

The empirical law records the dependence across lags by averaging
shifts of the periodically extended observations.
For \(y_1,\ldots,y_n\in E\) let \(y^{[n]}\in E^\Z\) denote the
periodic extension with \(y^{[n]}_t=y_t\) for \(1\le t\le n\).
For the shift \((\tau y)_j=y_{j+1}\), define
\[
  \mathcal R_n=\frac{1}{n}\sum_{t=1}^n\delta_{\tau^tY^{[n]}}
  \in\mathcal P_{\mathrm s}(E^\Z).
\]
On this space \(Y_0\) and \(\mathcal H_{-1}\) refer to the coordinate
pair and its strict past. When a law \(Q\) has finite first moment,
\(\lambda_0=\phi(\sum_{j\ge1}\alpha_jX_{-j})\) is defined \(Q\)-almost
surely by stationarity and summability.

The process-level rate compares the conditional law under a candidate
stationary process with the Hawkes transition law. Minimizing this rate
at a prescribed mean count gives the count large deviation principle.

\begin{theorem}
\label{thm:ldp}
Under \eqref{eq:deviation-assumptions} and either initialization,
\(\mathcal R_n\) satisfies an LDP at
speed \(n\) on \(\mathcal P_{\mathrm s}(E^\Z)\) with good rate
\begin{equation}
  \mathcal J(Q)
   =\E_Q H\left(
        Q(Y_0\in\cdot\mid\mathcal H_{-1})\mid P_{\lambda_0}
       \right)
  \label{eq:entropy-rate}
\end{equation}
for laws \(Q\) with finite first moment, and \(+\infty\) otherwise.
The unique zero of \(\mathcal J\) is \(\pi\).
The cumulative count \(N_n/n\) satisfies an LDP at speed \(n\)
with good rate
\begin{equation}
 I_Z(z)=\inf_{\substack{Q:\,\mathcal J(Q)<\infty\\ \E_Q Z_0=z}}\mathcal J(Q).
 \label{eq:count-ldp}
\end{equation}
Its unique zero is \(\mu\).
\end{theorem}

With exponential mark moments of every positive order, we can also
prescribe the mean aggregate mark in the contraction.

\begin{theorem}
\label{thm:joint-ldp}
Assume \eqref{eq:deviation-assumptions} and \(M_q(s)<\infty\)
for every \(s>0\).
Under either initial law, \(S_n/n\) satisfies an LDP at speed \(n\)
on \(\R^2\) with good rate
\begin{equation}
  I(y)=\inf_{\substack{Q\in\mathcal P_{\mathrm s}(E^\Z)\\
                      \E_QY_0=y}}
         \mathcal J(Q),
  \label{eq:joint-ldp}
\end{equation}
where the constraint is over laws with finite first moment. The
unique zero of \(I\) is \(\theta\). Under either initial law, for
every \(v\in\R^2\) the limiting log moment generating function per
period (the pressure)
\begin{equation}
  \Lambda(v)=\lim_{n\to\infty}\frac1n\log\E_\star e^{v^\top S_n}
    =\sup_{Q:\,\mathcal J(Q)<\infty}
       \left(v^\top\E_QY_0-\mathcal J(Q)\right)
  \label{eq:pressure}
\end{equation}
exists and is finite, and \(I(y)=\sup_{v\in\R^2}(v^\top y-\Lambda(v))\).
\end{theorem}

\subsection{Joint moderate deviations}
\label{sec:moderate}

For a nonnegative definite matrix \(\Sigma\), let \(\Sigma^\dagger\)
denote its Moore--Penrose pseudoinverse.

At scales between Gaussian fluctuations and large deviations, the
stationary covariance determines the quadratic rate.

\begin{theorem}
\label{thm:mdp}
Assume \eqref{eq:deviation-assumptions}. Let \(c_n/\sqrt n\to\infty\)
and \(c_n/n\to0\). For either initialization
\(\star\in\{\pi,\varnothing\}\), the vectors
\((S_n-\E_\star S_n)/c_n\) satisfy an LDP at speed \(c_n^2/n\)
with good rate
\begin{equation}
  J(y)=
  \begin{cases}
    \tfrac12y^\top\Sigma^\dagger y, & y\in\operatorname{Ran}(\Sigma),\\
    +\infty, & y\notin\operatorname{Ran}(\Sigma),
  \end{cases}
  \qquad
  \Sigma\text{ as in \eqref{eq:fclt}}.
  \label{eq:mdp}
\end{equation}
By Proposition~\ref{prop:rank} both marginal variances are positive,
and the scalar contractions have rates \(z^2/(2\Sigma_{11})\) and
\(z^2/(2\Sigma_{22})\), respectively.
From an empty history, centering by \(n\theta\) gives the same MDP if
\begin{equation}
 B_n=o(c_n), \qquad B_n\text{ as in \eqref{eq:empty-bound}}.
 \label{eq:mdp-centering-tail}
\end{equation}
\end{theorem}

\subsubsection{The role of the growth and memory assumptions}

The intensity bounds keep \(\log\lambda_t\) bounded in the log-likelihood
ratio relative to the independent unit-rate marked Poisson model.
The upper bound also lets us dominate the counts and aggregate marks
by a marked Poisson sequence with independent observations. In the
subcritical affine model studied by Wang~\cite{Wang2023}, the
pressure for the counts can become infinite beyond a finite
positive value of the exponential parameter. A deviation theorem
covering that model must therefore allow the pressure to take the
value \(+\infty\). Unbounded intensity functions with sublinear
growth, as in the continuous-time work of Zhu~\cite{Zhu2014}, call
for different likelihood and exponential tail estimates. The mark
distribution can restrict the domain of the pressure even when
\(\alpha=0\). In that compound Poisson case, the pressure is
infinite at any positive mark parameter \(v_x\) for which
\(M_q(v_x)=+\infty\).
Exponential and Gamma marks satisfy the moment condition of
Theorems~\ref{thm:ldp} and~\ref{thm:mdp}.

A first kernel moment would make the history weights
\(\sum_{i\ge j}\alpha_i\) summable over \(j\), allowing a Poisson
corrector that sums future mean deviations from equilibrium.
The projection proof in Section~\ref{sec:proofs} sums the
effects of single observations. A summable kernel suffices for an
exponentially negligible approximation error under actual-mean
centering. For empty-history stationary centering at all moderate
scales, \(B_n=O(\sqrt n)\) suffices. For example,
\(\alpha_j=O(j^{-3/2})\) gives this bound and is used in the
affine MDP of Wang~\cite{Wang2023}. At the Gaussian scale,
Proposition~\ref{prop:empty} uses \(B_n=o(\sqrt n)\).

\subsection{Affine and saturating examples}
\label{sec:examples}

\subsubsection{The affine rate}

For \(\phi(x)=\nu+x\), summing the martingale projections in
\eqref{eq:covariance} gives the full covariance matrix. The diagonal
entries recover the marginal variances of Wang~\cite{Wang2022}, and
the off-diagonal entries give the cross covariance in the joint limit.

The following formulas quantify how the mark variance and feedback
strength enter the long-run covariance.

\begin{corollary}
\label{cor:affine}
Let \(\phi(x)=\nu+x\) with \(\nu>0\), and assume \(mA<1\).
Then the parameters in \eqref{eq:fclt} are
\begin{equation}
  \mu=\frac{\nu}{1-mA},\qquad
  \Sigma=\frac{\nu}{(1-mA)^3}
    \begin{pmatrix}
      1+A^2v & m+Av\\
      m+Av & m_2
    \end{pmatrix}.
  \label{eq:affine-covariance}
\end{equation}
\end{corollary}

\subsubsection{A computable saturating model}
\label{sec:example}

Take \(\alpha_1=1\), \(\alpha_j=0\) for \(j\ge2\),
\(q=(\delta_1+\delta_2)/2\), and
\(\phi(x)=\nu+a\min(x,1)\), with \(\nu>0\), \(a\ge0\), and \(am<1\).
Because a nonzero aggregate mark is at least one, the next rate
depends only on \(B_t=\mathbf 1_{\{Z_t>0\}}\), with
\(\lambda_i=\nu+ai\) in state \(i\in\{0,1\}\).
For \(v=(v_z,v_x)^\top\), define \(D(v)=e^{v_z}M_q(v_x)\).
Weight each transition by \(e^{v^\top Y_t}\) and set
\(K_v(i,j)=\E[e^{v^\top Y_t}\mathbf 1_{\{B_t=j\}}\mid B_{t-1}=i]\).
The resulting matrix has entries
\[
 K_v(i,0)=e^{-\lambda_i},\qquad
 K_v(i,1)= e^{-\lambda_i}\big(\exp(\lambda_i D(v))-1\big).
\]
Indeed \(Y_t=0\) on a transition into state zero, and the compound
Poisson transform of \(Y_t\) gives the sum over both destinations.
For an initial row vector \(p\), the transform of \(S_n\) is
\(pK_v^n\mathbf 1\). All entries of \(K_v\) are positive, so its
Perron eigenvalue gives the pressure
\begin{equation}
\label{eq:two-state-pressure}
 \Lambda(v)=\log\!\left(\frac{
 a_0+b_1+\sqrt{(a_0-b_1)^2+4a_1b_0}}{2}\right),
 \qquad
 a_i=K_v(i,0),\quad b_i=K_v(i,1).
\end{equation}
For \(y=\nabla\Lambda(v)\),
Theorem~\ref{thm:joint-ldp} gives \(I(y)=v^\top y-\Lambda(v)\).
Table~\ref{tab:two-state} evaluates this identity for four choices
of \(v\) at \((\nu,a)=(0.7,0.35)\).

\begin{table}[htbp]
\centering
\caption{Joint rate values from the two-state pressure.}
\label{tab:two-state}
\begin{tabular}{rrrrr}
\hline
\(v_z\) & \(v_x\) & \(y_z\) & \(y_x\) & \(I(y)\) \\
\hline
\(0.00\) & \(0.00\) & \(0.9065\) & \(1.3597\) & \(0.0000\) \\
\(0.30\) & \(0.00\) & \(1.3466\) & \(2.0199\) & \(0.0694\) \\
\(0.00\) & \(0.20\) & \(1.3551\) & \(2.1002\) & \(0.0787\) \\
\(0.45\) & \(-0.25\) & \(1.0144\) & \(1.4585\) & \(0.0124\) \\
\hline
\end{tabular}
\end{table}

The long-run covariance is also explicit. Let \(p_i=1-e^{-\lambda_i}\),
\(d=p_1-p_0\), \(p_*=p_0/(1-d)\), \(r=(1,m)^\top\), and
\(\mu=\nu+ap_*\). Then \(p_*\) is the stationary probability of
state one and
\[
 \Sigma=\mu\begin{pmatrix}1&m\\m&m_2\end{pmatrix}
       +\left(a^2p_*(1-p_*)+
               \frac{2a\mu(1-p_*)}{1-d}\right)rr^\top ,
 \qquad m_2=\int\ell^2\,q(\mathrm d\ell).
\]
Given \(B_{t-1}\), the compound Poisson law gives
\begin{align*}
 \E[Y_t\mid B_{t-1}]&=(\nu+aB_{t-1})r,\\
 \Cov(Y_t,Y_t\mid B_{t-1})&=(\nu+aB_{t-1})
                          \begin{pmatrix}1&m\\m&m_2\end{pmatrix}.
\end{align*}
The law of total covariance therefore gives the one-period
covariance as the first matrix term above plus
\(a^2p_*(1-p_*)rr^\top\). For the lagged terms, the transition
mean is \(p_0+dB_t\) and \(p_*=p_0+dp_*\), so iteration gives
\[
 \E[B_{t+k-1}-p_*\mid\F_t]=d^{k-1}(B_t-p_*),\qquad
 \E[Y_{t+k}\mid\F_t]=r[\mu+a d^{k-1}(B_t-p_*)]
 \quad (k\ge1).
\]
Using \(Y_tB_t=Y_t\) and \(\E Y_t=\mu r\), we obtain
\[
 \Cov(Y_t,Y_{t+k})
 =a d^{k-1}\E[Y_t(B_t-p_*)]r^\top
 =a d^{k-1}\mu(1-p_*)rr^\top .
\]
The negative lags give the transposes, and
\(\sum_{k\ge1}d^{k-1}=1/(1-d)\) gives the stated long-run covariance. At the parameters in
Table~\ref{tab:two-state}, the entries \((\Sigma_{11},\Sigma_{12},\Sigma_{22})\)
are \((1.2410,1.8615,3.0189)\), matching the Hessian of
\eqref{eq:two-state-pressure} at zero.

\section{Conclusion}
\label{sec:conclusion}

The cumulative count and mark satisfy a strong law of large numbers and the same
joint Gaussian limit under stationary and empty-history
initialization, with each process centered by its own mean in the
Gaussian limit. An integrated kernel tail controls the change to
stationary centering. When the intensity function is bounded above
and away from zero, the empirical-process LDP has a conditional
entropy rate. Contraction gives the count LDP and, under stronger
mark moments, the joint count and mark LDP.
The empirical-process result also provides the covariance
concentration needed for the joint MDP. The finite-horizon projection
estimates control the effects of the remote past and of the end of the
observation window at moderate scales under a summable kernel. The same
stationary covariance
governs the Gaussian and moderate fluctuations.

\section{Proofs}
\label{sec:proofs}

\subsection*{Proof of Proposition~\ref{prop:stationary}}

\paragraph{Step 1. Stationary construction.}
Set \(X_t^{(0)}=0\) for every \(t\in\mathbb Z\). For \(r\in\mathbb N_0\),
define \(\lambda_t^{(r+1)}=\phi(\sum_{j=1}^{\infty}\alpha_j X_{t-j}^{(r)})\)
and \(X_t^{(r+1)}=X_t(\lambda_t^{(r+1)})\) using \eqref{eq:poisson}.
Each iterate is a shift-equivariant function of the innovations up to time
\(t\). Since \(\phi(x)\le a+Kx\) for \(x\ge0\), stationarity and the
conditional mean \(m\lambda_t^{(r+1)}\) give
\[
  \E X_0^{(r+1)}\le ma+\rho\,\E X_0^{(r)},
  \qquad
  \E\lambda_0^{(r+1)}\le \frac{a}{1-\rho}.
\]
The finite first moments ensure that the convolution defining each
iterate is finite almost surely. For \(r\ge1\), \eqref{eq:strip} gives
\[
  \E|X_0^{(r+1)}-X_0^{(r)}|
  \le mK\sum_{j=1}^{\infty}\alpha_j\E|X_{-j}^{(r)}-X_{-j}^{(r-1)}|
  =\rho\,\E|X_0^{(r)}-X_0^{(r-1)}|.
\]
Since \(\E|X_0^{(1)}-X_0^{(0)}|=ma\), iteration and stationarity
of each pair of iterates yield
\[
 \sum_{r\ge0}\E|X_t^{(r+1)}-X_t^{(r)}|
 \le ma\sum_{r\ge0}\rho^r=\frac{ma}{1-\rho}.
\]
The absolute sum is finite almost surely, simultaneously at all
integer \(t\). This gives almost sure and \(L^1\) convergence
to a stationary causal process \(X_t\). For
\(\lambda_t=\phi(\sum_{j=1}^{\infty}\alpha_jX_{t-j})\), the Lipschitz
inequality gives
\[
  \lVert\lambda_t^{(r+1)}-\lambda_t\rVert_1
  \le KA\lVert X_0^{(r)}-X_0\rVert_1\longrightarrow0 .
\]
By \eqref{eq:strip},
\(\lVert X_t^{(r+1)}-X_t(\lambda_t)\rVert_1
  =m\lVert\lambda_t^{(r+1)}-\lambda_t\rVert_1\).
Hence \(X_t=X_t(\lambda_t)\) almost surely, and defining
\(Z_t=Z_t(\lambda_t)\) yields \eqref{eq:model}.

From \eqref{eq:moments}, the triangle inequality in \(L^2\), and
\(\phi(x)\le a+Kx\), we obtain
\begin{align*}
  \lVert X_0^{(r+1)}\rVert_2
  &\le m\lVert\lambda_0^{(r+1)}\rVert_2+
        \sqrt{m_2\E\lambda_0^{(r+1)}}\\
  &\le ma+\rho\,\lVert X_0^{(r)}\rVert_2
        +\sqrt{\frac{m_2a}{1-\rho}}.
\end{align*}
For the convolution bound used here, stationarity and the triangle
inequality give, for each \(J\ge1\),
\[
  \left\lVert\sum_{j=1}^J\alpha_j X_{-j}^{(r)}\right\rVert_2
  \le \sum_{j=1}^J\alpha_j\lVert X_{-j}^{(r)}\rVert_2
  \le A\lVert X_0^{(r)}\rVert_2 .
\]
The same bound holds for the infinite sum by Fatou's lemma. Set
\(C=ma+\sqrt{m_2a/(1-\rho)}\). Iterating the recursion from
\(X_0^{(0)}=0\) and using \eqref{eq:contraction} gives
\[
  \lVert X_0^{(r)}\rVert_2
      \le C\sum_{k=0}^{r-1}\rho^k\le \frac{C}{1-\rho}
      \qquad (r\ge1).
\]
By almost sure convergence and Fatou's lemma,
\[
  \E X_0^2\le\liminf_{r\to\infty}\E[(X_0^{(r)})^2]
     \le \frac{C^2}{(1-\rho)^2}.
\]
It follows that

\[
\lVert\lambda_0\rVert_2\le a+KA\lVert X_0\rVert_2.
\]
The conditional Poisson law gives
\[
\E Z_0^2=\E\lambda_0+\E\lambda_0^2<\infty.
\]
The process \(Y_t\) is a shift-equivariant function of independent,
identically distributed innovations and is therefore ergodic.

\paragraph{Step 2. Affine envelope.}
Apply Step 1 to \(x\mapsto a+Kx\), whose contraction factor is
also \(\rho\). Write its stationary recursion on the same
Poisson measures as
\[
 \widehat\lambda_t=a+K\sum_{j\ge1}\alpha_j\widehat X_{t-j},
 \qquad
 (\widehat Z_t,\widehat X_t)
    =(Z_t(\widehat\lambda_t),X_t(\widehat\lambda_t)).
\]
The starting iterate \(X_t^{(0)}=0\) is bounded by \(\widehat X_t\)
for all \(t\). If \(X_s^{(r)}\le\widehat X_s\) for every \(s\),
then
\[
 \lambda_t^{(r+1)}
 =\phi\Big(\sum_{j\ge1}\alpha_jX_{t-j}^{(r)}\Big)
 \le a+K\sum_{j\ge1}\alpha_jX_{t-j}^{(r)}
 \le\widehat\lambda_t .
\]
Monotonicity of \(Z_t(h)\) and \(X_t(h)\) in \(h\) gives the
coordinatewise bound on the next iterate. The mark bound passes
to the almost sure limit, and applying the same threshold
inequality to the limit gives
\((Z_t^\pi,X_t^\pi)\le(\widehat Z_t,\widehat X_t)\).

For the empty-history recursion, \(X_s^\varnothing=0\le\widehat X_s\)
for \(s\le0\). If the bound holds at every \(s<t\), then for \(t\ge1\)
\[
 \lambda_t^\varnothing
 \le a+K\sum_{j\ge1}\alpha_j X_{t-j}^\varnothing
 \le\widehat\lambda_t,
 \qquad
 (Z_t^\varnothing,X_t^\varnothing)
 \le (\widehat Z_t,\widehat X_t).
\]
This proves the bound by induction over \(t\).

\paragraph{Step 3. Response and uniqueness.}
For any two admissible histories the recursion is well defined at
each positive time by induction, using the growth bound and
integrability of the initial contributions. Conditional on the
joint past, \eqref{eq:strip} and the Lipschitz bound imply
\[
 d_k\le\sum_{i=1}^{k-1}b_i d_{k-i}
             +\sum_{j\ge1}b_{k+j-1}\E|x_j-x'_j|.
\]
Let \(g_k=\sum_{j\ge1} b_{k+j-1}\E|x_j-x'_j|\). Induction on
\(k\), using \(R_0=1\) and the recursion for \(R\), gives
\begin{align*}
 d_k
 &\le g_k+\sum_{j=1}^{k-1}b_j\sum_{i=1}^{k-j}R_{k-j-i}g_i\\
 &=g_k+\sum_{i=1}^{k-1}\left(\sum_{j=1}^{k-i}b_jR_{k-i-j}\right)g_i
   =\sum_{i=1}^{k}R_{k-i}g_i .
\end{align*}
The expected count discrepancy is \(d_k/m\) by \eqref{eq:strip}.
The same calculation applies with the expectations conditional
on the given histories.

For uniqueness, take the histories from any two integrable stationary
laws and set \(C=\E X_0+\E X'_0\). Then
\(0\le g_k\le C\sum_{j\ge k}b_j\to0\), and dominated convergence
in the convolution with \(R\) gives \(d_k\to0\).
For a block of length \(l\),
\[
 \sum_{i=0}^{l-1}\E\lVert Y_{k+i}-Y'_{k+i}\rVert
   \le (1+m^{-1})\sum_{i=0}^{l-1}d_{k+i}\longrightarrow0 .
\]
Testing the two block laws against bounded Lipschitz functions
therefore gives the same integrals, since both marginal laws are
independent of \(k\) by stationarity. The block laws determine the
full laws.

\paragraph{Step 4. Coupling to the empty history.}
For the stationary and empty-history processes, set
\(e_t=\E|X_t^\pi-X_t^\varnothing|\) and
\(p_t=\sum_{j\ge t} b_j\) for \(t\ge1\).
Equation~\eqref{eq:response} gives
\begin{equation}
 e_t\le m\mu\sum_{i=0}^{t-1}R_i p_{t-i}\longrightarrow0.
 \label{eq:empty-recursion}
\end{equation}
Dominated convergence theorem gives the limit since \(p_t\to0\) and
\(\sum_i R_i<\infty\).

\subsection*{Proof of Theorem~\ref{thm:limit}}

\paragraph{Step 1. Summable Poisson projections.}
For \(U\in L^2\) let \(P_t U=\E[U\mid\F_t]-\E[U\mid\F_{t-1}]\).
Replace \(\Pi_t\) by an independent copy, with the other innovations
shared, as in Wu~\cite{Wu2005}. Denote the resampled observations by
\(Y'_j\). Let \(\mathcal G_t=\F_t\vee\sigma(\Pi'_t)\), where \(\Pi'_t\)
is the independent replacement. The two histories at time \(t\)
differ only in their newest mark. The response formula gives, for
\(k\ge1\),
\[
 \E[|X_{t+k}-X'_{t+k}|\mid\mathcal G_t]
 \le |X_t-X'_t|\sum_{i=1}^kR_{k-i}b_i
 =R_k|X_t-X'_t|.
\]
The conditional expected absolute count discrepancy is the
conditional mark discrepancy divided by \(m\). Conditioning
on \(\F_t\) and using the resampling identity gives
\begin{equation}
 \lVert P_tY_{t+k}\rVert
 \le \E[\lVert Y_{t+k}-Y'_{t+k}\rVert\mid\F_t]
 \le (1+m^{-1})R_k\,\E[|X_t-X'_t|\mid\F_t].
 \label{eq:single-innovation}
\end{equation}
The first step uses \(\E[Y'_{t+k}\mid\F_t]=\E[Y_{t+k}\mid\F_{t-1}]\).
By the affine envelope and conditional Jensen's inequality the
last conditional expectation is uniformly bounded in \(L^2\).
At \(k=0\) use the uniform second moment of \(Y_t\).
Consequently, for either initialization,
\begin{equation}
 \lVert P_tY_{t+k}\rVert_2\le C R_k,\qquad
 t\in\Z,\quad k\ge0.
 \label{eq:hannan}
\end{equation}
In stationarity this is Hannan's summable projection condition
\cite[Eq.~(5.1)]{VolnyWang2014}.

For a history \(x=(X_{t-1},X_{t-2},\ldots)\) before time \(t\),
write \(T(x,u)=(u,x_1,x_2,\ldots)\) for the update with newest mark \(u\)
and define the future mean response
\[
 H_{x,k}(u)=\E_{T(x,u)}Y_k-\E_{T(x,0)}Y_k,\qquad k\ge1 .
\]
The index \(k\) here counts periods after the update.
By \eqref{eq:response}, the \(H_{x,k}\) are Lipschitz with constants
at most \(C R_k\), and \(\lVert H_{x,k}(u)\rVert\le C R_k u\).
For \(y=(z,u)^\top\) and \(l\ge0\), define
\[
 f_{x,l}(y)=y+\sum_{k=1}^l H_{x,k}(u),\qquad
 f_x(y)=y+\sum_{k\ge1}H_{x,k}(u).
\]
All sums converge absolutely for each \(u\), and
\(\lVert f_x(z,u)\rVert\le C(z+u)\).
Let \(\xi_{t-1}=(X_{t-1},X_{t-2},\ldots)\). For \(k\ge1\), the conditional mean is
\[
 \E[Y_{t+k}\mid\F_t]=
 \E_{T(\xi_{t-1},0)}Y_k+H_{\xi_{t-1},k}(X_t).
\]
The first term is \(\F_{t-1}\)-measurable. The tower property then
gives
\[
 P_tY_{t+k}
 =H_{\xi_{t-1},k}(X_t)
     -\E[H_{\xi_{t-1},k}(X_t)\mid\F_{t-1}].
\]
For \(k=0\) the projection is \(Y_t-\E[Y_t\mid\F_{t-1}]\).
Thus \(D_{t,l}\) and \(D_t\), obtained by centering
\(f_{\xi_{t-1},l}(Y_t)\) and \(f_{\xi_{t-1}}(Y_t)\) conditionally
on \(\F_{t-1}\), satisfy
\begin{equation}
 D_{t,l}=\sum_{k=0}^lP_tY_{t+k},\qquad
 D_t=\sum_{k\ge0}P_tY_{t+k}\quad\text{in }L^2 .
 \label{eq:projection}
\end{equation}
We use this representation for the FCLT, the rank calculation,
and the MDP.

\paragraph{Step 2. Long-run covariance.}
In stationarity, the remote past of the independent
innovations is trivial by Kolmogorov's zero-one law. The backward
martingale convergence theorem therefore gives
\[
Y_t-\theta=\sum_{j\le t}P_jY_t,
\qquad\text{in \(L^2\)}.
\]
Orthogonality of projections at distinct times yields
\[
  \Cov_\pi(Y_0,Y_k)=
  \sum_{j\le\min(0,k)}\E_\pi[(P_jY_0)(P_jY_k)^\top].
\]
By the Cauchy--Schwarz inequality, stationarity, and the change of
indices \(i=-j\), \(l=k-j\),
\[
  \sum_{k\in\mathbb Z}\sum_{j\le\min(0,k)}
    \left\lVert\E_\pi[(P_jY_0)(P_jY_k)^\top]\right\rVert
  \le \sum_{i=0}^{\infty}\sum_{l=0}^{\infty}
        \lVert P_0Y_i\rVert_2\lVert P_0Y_l\rVert_2<\infty .
\]
The same change of indices, justified by absolute convergence, gives
\begin{equation}
  \sum_{k\in\mathbb Z}\Cov_\pi(Y_0,Y_k)
   =\sum_{i=0}^{\infty}\sum_{l=0}^{\infty}
         \E_\pi[(P_0Y_i)(P_0Y_l)^\top]
   =\E_\pi[D_0D_0^\top].
  \label{eq:covariance}
\end{equation}

\paragraph{Step 3. Strong law of large numbers.}
In stationarity, Birkhoff's ergodic theorem gives
\(S_n/n\to\E_\pi Y_0=\theta\) almost surely.
To transfer the limit to the empty-history process, we use the
stationary affine envelope \((\widehat Z_t,\widehat X_t)\) from
Proposition~\ref{prop:stationary}.
For a truncation length \(J\ge1\), form stationary lower and upper
aggregate marks \(L_t^{(r)},U_t^{(r)}\) recursively, starting from
\(L_t^{(0)}=0\) and \(U_t^{(0)}=\widehat X_t\). At step \(r\ge1\)
take the minimum and maximum of \(\phi\) over the interval
\[
 \left[\sum_{j=1}^J\alpha_j L_{t-j}^{(r-1)},\
       \sum_{j=1}^J\alpha_j U_{t-j}^{(r-1)}
           +\sum_{j>J}\alpha_j\widehat X_{t-j}\right].
\]
Use these two thresholds in \eqref{eq:poisson} to obtain the new
aggregate marks and the corresponding lower and upper counts.
The thresholds are predictable and ordered, and the upper
one is bounded by the affine threshold. The resulting pairs
are stationary causal factors of the innovations. To verify the
bounds, if \(t>rJ\) and \(1\le j\le J\), then
\(t-j>(r-1)J\). Thus for \(\star\in\{\pi,\varnothing\}\) the
induction hypothesis and the affine envelope give
\[
 \sum_{j=1}^J\alpha_j L_{t-j}^{(r-1)}
 \ \le\ \sum_{j\ge1}\alpha_j X_{t-j}^\star
 \ \le\ \sum_{j=1}^J\alpha_j U_{t-j}^{(r-1)}
           +\sum_{j>J}\alpha_j\widehat X_{t-j}.
\]
Taking the minimum and maximum of \(\phi\) over this interval,
then using monotonicity of the Poisson counts and marks in the
threshold, gives the induction step. Let
\(\delta_r=\E(U_0^{(r)}-L_0^{(r)})\). Denote the minimum
and maximum rates in the construction by
\(\lambda_t^{-,(r)}\) and \(\lambda_t^{+,(r)}\), and the corresponding
counts by \(Z_t^{-,(r)}\) and \(Z_t^{+,(r)}\). Then
\begin{align*}
 \lambda_t^{+,(r)}-\lambda_t^{-,(r)}
 &\le K\left(\sum_{j=1}^J\alpha_j(U_{t-j}^{(r-1)}-L_{t-j}^{(r-1)})
                    +\sum_{j>J}\alpha_j\widehat X_{t-j}\right),\\
 \delta_r=m\,\E(\lambda_0^{+,(r)}-\lambda_0^{-,(r)})
 &\le \rho\delta_{r-1}+Km\,\E\widehat X_0\sum_{j>J}\alpha_j .
\end{align*}
The second line uses \eqref{eq:strip} and stationarity. For \(t>rJ\),
\[
 \lVert Y_t^\pi-Y_t^\varnothing\rVert
 \le Z_t^{+,(r)}-Z_t^{-,(r)}+U_t^{(r)}-L_t^{(r)}.
\]
The expectation of the right side is \((1+m^{-1})\delta_r\).
For fixed \(r,J\), the ergodic theorem for these stationary widths
and iteration of the bound on \(\delta_r\) give
\[
 \limsup_{n\to\infty}\frac{1}{n}\lVert S_n-S_n^\varnothing\rVert
 \le (1+m^{-1})
       \left(\rho^r\E\widehat X_0
             +\frac{Km\,\E\widehat X_0}{1-\rho}\sum_{j>J}\alpha_j\right)
 \quad\text{almost surely}.
\]
The finitely many indices \(t\le rJ\) do not affect the limit.
Apply the bound on a common probability-one event for all integer
\(r,J\), then let both tend to infinity. The stationary strong
law gives the same limit for \(S_n^\varnothing/n\).

\paragraph{Step 4. Stationary functional limit.}
We first prove the stationary FCLT using the summable projections
in \eqref{eq:hannan}. For any stationary square-integrable vector sequence
\((V_t)_{t\in\mathbb Z}\), \(T>0\), \(\varepsilon>0\), and \(nT\ge1\),
\begin{equation}
  \E\left[\max_{1\le t\le\lfloor nT\rfloor}\frac{\lVert V_t\rVert^2}{n}\right]
  \le \varepsilon^2+\frac{\lfloor nT\rfloor}{n}
       \E\left[\lVert V_0\rVert^2
                 \mathbf{1}_{\{\lVert V_0\rVert>\varepsilon\sqrt n\}}\right].
  \label{eq:max-jump}
\end{equation}
This follows by bounding the maximum of the squared terms that exceed
\(\varepsilon^2\) by their sum. For fixed \(\varepsilon\) the second
term tends to zero by dominated convergence theorem. Letting \(\varepsilon\)
decrease to zero gives convergence to zero of the left side.

Let \(V_{t,k}=P_tY_{t+k}\) for \(k\in\mathbb N_0\) and \(t\in\mathbb Z\),
and let \(M_h=\sum_{t=1}^{h}D_t\). The \(L^2\) projection expansion and
\eqref{eq:hannan} give, for \(h\ge0\),
\[
  S_h-h\theta-M_h
    =\sum_{k=0}^{\infty}
      \left(\sum_{t=1}^{h}V_{t-k,k}-\sum_{t=1}^{h}V_{t,k}\right).
\]
For a fixed \(k\ge1\), write the term in parentheses as
\[
 B_{h,k}=\sum_{t=1-k}^{0}V_{t,k}-\sum_{t=h-k+1}^{h}V_{t,k}.
\]
Each boundary sum contains \(k\) terms with
\(1-k\le t\le n\) when \(0\le h\le n\). For \(n\ge k\), stationarity
of \((V_{t,k})_t\) and \(n+k\le2n\) give
\begin{align*}
 \frac1n\E\max_{0\le h\le n}\lVert B_{h,k}\rVert^2
 &\le \frac{4k^2}{n}\E\max_{1-k\le t\le n}\lVert V_{t,k}\rVert^2\\
 &\le 4k^2\,\E\max_{1\le t\le 2n}
                       \frac{\lVert V_{t,k}\rVert^2}{n}
 \longrightarrow0 .
\end{align*}
The limit uses \eqref{eq:max-jump} with \(T=2\) and
\(V_t=V_{t,k}\). For \(k=0\) the two partial sums are identical for
every \(h\), so their difference is zero.

For each \(k\), the two partial sums are martingales in \(h\) with
filtrations \(\F_{h-k}\) and \(\F_h\), respectively.
Doob's \(L^2\) maximal inequality applied to their norms and
orthogonality of their increments give
\[
  \left\lVert\max_{0\le h\le n}
     \left\lVert\sum_{t=1}^{h}V_{t-k,k}-\sum_{t=1}^{h}V_{t,k}\right\rVert
  \right\rVert_2
    \le 4\sqrt n\,\lVert P_0Y_k\rVert_2.
\]
For \(k>J\), the sum of these bounds after division by \(\sqrt n\) is
at most \(4\sum_{k=J+1}^{\infty}\lVert P_0Y_k\rVert_2\), which tends
to zero by \eqref{eq:hannan}. Taking \(n\to\infty\) for fixed \(J\)
and then \(J\to\infty\) proves
\begin{equation}
  \frac{1}{\sqrt n}\max_{0\le h\le n}
      \lVert S_h-h\theta-M_h\rVert
  \longrightarrow 0\quad\text{in }L^2.
  \label{eq:martingale-approximation}
\end{equation}
The process \(M^{(n)}(s)=n^{-1/2}M_{\lfloor ns\rfloor}\) is a martingale
with respect to \(\F_{\lfloor ns\rfloor}\). Its matrix of optional
quadratic covariations at every fixed \(s>0\) satisfies
\[
  \left[M^{(n)}\right](s)
   =\frac{1}{n}\sum_{t=1}^{\lfloor ns\rfloor}D_tD_t^\top
   \longrightarrow s\,\E[D_0D_0^\top]
   \quad\text{almost surely}
\]
by Birkhoff's ergodic theorem. By applying \eqref{eq:max-jump} to
\(V_t=D_t\) and using the Cauchy--Schwarz inequality, the expected
maximal jump of \(M^{(n)}\) on \([0,T]\) tends to zero for every \(T>0\).
The multidimensional martingale functional central limit theorem
\cite[Theorem~2.1(i)]{Whitt2007} now gives
\(M^{(n)}\Rightarrow\Sigma^{1/2}B\) by \eqref{eq:covariance}.
Equation~\eqref{eq:martingale-approximation} transfers this limit to the
centered stationary partial sums.

\paragraph{Step 5. Functional limit from an empty history.}
Write \(C_t=\lVert Y_t-Y_t^\varnothing\rVert\), with \(Y_t=Y_t^\pi\).
By the strip identities and \eqref{eq:empty-recursion},
\(\E C_t\le (1+m^{-1})e_t\to0\).
Both pairs are bounded coordinatewise by the same affine envelope,
so \(C_t\le U_t:=\lVert(\widehat Z_t,\widehat X_t)^\top\rVert\).
For \(M>0\), stationarity of the envelope gives
\[
 \E C_t^2\le M\,\E C_t+\E[U_t^2\mathbf 1_{\{U_t>M\}}]
              =M\,\E C_t+\E[U_0^2\mathbf 1_{\{U_0>M\}}].
\]
Let \(t\to\infty\) and then \(M\to\infty\). Since \(U_0\in L^2\),
this gives \(\lVert C_t\rVert_2\to0\). Consequently
\(W_t=Y_t-Y_t^\varnothing-\E(Y_t-Y_t^\varnothing)\) satisfies
\(\lVert W_t\rVert_2\le\lVert C_t\rVert_2\to0\).
From \eqref{eq:hannan},
\[
\lVert P_{t-k}W_t\rVert_2\le C R_k,
\qquad\text{for \(k\ge0\)}.
\]
The remote past of \((\F_t)\) is trivial, so
\[
W_t=\sum_{k\ge0}P_{t-k}W_t,
\qquad\text{in \(L^2\).}
\]
Apply Doob's inequality to the partial sums of each sequence
\((P_{t-k}W_t)_{t\ge1}\) and the triangle inequality to the sum over
\(k\). This gives
\[
 \frac{1}{\sqrt n}
 \left\lVert\max_{0\le h\le n}
        \left\lVert\sum_{t=1}^{h}W_t\right\rVert\right\rVert_2
 \le 2\sum_{k\ge0}\left(
           \frac1n\sum_{t=1}^n\lVert P_{t-k}W_t\rVert_2^2
                       \right)^{1/2}\longrightarrow0 .
\]
For fixed \(k\), use \(\lVert P_{t-k}W_t\rVert_2\le\lVert W_t\rVert_2\)
and Ces\`aro convergence. Summability of \(R\) gives dominated
convergence in the outer sum. This transfers the stationary
limit to the empty-history process centered by its actual mean.

\subsection*{Proof of Proposition~\ref{prop:empty}}

Summing \eqref{eq:empty-recursion} and changing the order of
summation gives
\[
 \sum_{t=1}^n e_t
 \le m\mu\sum_{i=0}^{n-1}R_i\sum_{s=1}^{n-i}p_s
 \le \frac{m\mu}{1-\rho}\sum_{s=1}^n p_s
 =\frac{m\mu Km}{1-\rho} B_n .
\]
By the triangle inequality and the strip identities,
\begin{align*}
 \E\max_{0\le h\le n}\lVert S_h^\pi-S_h^\varnothing\rVert
 &\le \sum_{t=1}^n \E\big[|Z_t^\pi-Z_t^\varnothing|
                       +|X_t^\pi-X_t^\varnothing|\big]\\
 &=(1+m^{-1})\sum_{t=1}^n e_t .
\end{align*}
This gives \eqref{eq:empty-bound}.

The supremum of the deterministic bias for \(h\le n\) obeys the
same bound, which gives sufficiency for stationary-mean centering
by Theorem~\ref{thm:limit}. Under \eqref{eq:lower-slope}, monotonicity
of \(\phi\) gives pathwise domination of the empty-history
process by the stationary process. For each \(t\ge1\),
\[
 \lambda_t^\pi-\lambda_t^\varnothing
 \ge \ell_*\sum_{j\ge t}\alpha_j X_{t-j}^\pi.
\]
Taking expectations, using \(\E X_{t-j}^\pi=m\mu\), and
summing in \(t\) gives
\[
 \E_\pi N_n-\E_\varnothing N_n
 =\sum_{t=1}^n\E(\lambda_t^\pi-\lambda_t^\varnothing)
 \ge \ell_*m\mu \sum_{t=1}^n\sum_{j\ge t}\alpha_j
 =\ell_*m\mu B_n ,
 \qquad \mu\ge a>0.
\] 
Set
\[
 U_n=\frac{S_n^\varnothing-\E_\varnothing S_n}{\sqrt n},
 \qquad
 b_n=\frac{n\theta-\E_\varnothing S_n}{\sqrt n},
 \qquad
 V_n=\frac{S_n^\varnothing-n\theta}{\sqrt n}=U_n-b_n .
\]
If stationary-mean centering has the asserted limit, both \(U_n\)
and \(V_n\) converge to \(\mathcal N(0,\Sigma)\). Tightness gives
an \(M<\infty\) such that for all large \(n\),
\(\Prob(\lVert U_n\rVert\le M,\lVert V_n\rVert\le M)>0\).
Since \(U_n-V_n=b_n\) is deterministic, this implies
\(\lVert b_n\rVert\le2M\). Along any subsequence with
\(b_n\to b\), for all \(w\in\R^2\),
\[
 e^{-w^\top\Sigma w/2}
 =\lim_n\E e^{\mathrm i w^\top V_n}
 =e^{-\mathrm i w^\top b} e^{-w^\top\Sigma w/2}.
\]
The Gaussian characteristic function is nonzero, so \(b=0\).
It follows that \(b_n\to0\), and the lower bound on the count
bias gives
\[
 0\le \frac{B_n}{\sqrt n}
       \le \frac{(b_n)_1}{\ell_*m\mu}\longrightarrow0 .
\]
This proves necessity.

\subsection*{Proof of Proposition~\ref{prop:rank}}

\paragraph{Step 1. Zero-variance directions.}
If \(a=0\), all the Picard iterates and the empty-history recursion
are zero. If \(a>0\), stationarity and \(\mu=0\) would force all
the marks and intensities to vanish, contradicting \(\phi(0)=a>0\).
Thus \(\Prob_\pi(\lambda_0>0)>0\).

For an admissible past \(x\) before time zero, set
\[
 F_k^x(u)=\E_{T(x,u)}Z_k,\qquad
 G_x(u)=\sum_{k\ge1}(F_k^x(u)-F_k^x(0)).
\]
The response bound and summability of \(R_k\) make \(G_x\)
Lipschitz, with \(G_x(0)=0\). Write \(r_+=\max(r,0)\).
For each fixed \(k\), \(F_k^x(u)\ge0\), so for \(u>0\),
\[
 0\le\frac{(F_k^x(0)-F_k^x(u))_+}{u}
 \le \min\{F_k^x(0)/u,\ R_k/m\}.
\]
Therefore
\[
 \frac{G_x(u)}{u}\ge
 -\sum_{k\ge1}\min\left\{\frac{F_k^x(0)}u,\frac{R_k}{m}\right\}.
\]
The sum on the right tends to zero by dominated convergence theorem,
so \(\liminf_{u\to\infty}G_x(u)/u\ge0\).
By the common conditional mean mark relation,
\(f_x(z,u)=(z,u)^\top+(1,m)^\top G_x(u)\).
Therefore for \(w=(c,d)^\top\), \(w^\top D_0\) is the
conditional centering of
\(H_x(z,u)=cz+du+(c+dm)G_x(u)\) evaluated at \(Y_0\).
In particular, \eqref{eq:projection} and \eqref{eq:covariance} give
\[
 w^\top\Sigma w=\E_\pi\big[\Var(H_{\xi_{-1}}(Z_0,X_0)\mid\F_{-1})\big].
\]
If this is zero, then for almost every past with \(\lambda_0>0\),
\(H_x(Z_0,X_0)\) is conditionally constant. That constant is
zero because the conditional probability of \((Z_0,X_0)=(0,0)\) is
\(\exp(-\lambda_0)>0\).

\paragraph{Step 2. Nonconstant marks.}
Suppose \(v>0\), and choose two points \(0<\ell_1<\ell_2\) in the
support of \(q\). Given \(\F_{-1}\) with \(\lambda_0>0\), each event
\(\{Z_0=j\}\) for \(j\in\mathbb N\) has positive probability.
For \(i=1,2\) and \(\varepsilon>0\), independence of the marks gives
\[
 \Prob\big(|X_0-j\ell_i|<\varepsilon\mid Z_0=j,\F_{-1}\big)
   \ge q\big((\ell_i-\varepsilon/j,\ell_i+\varepsilon/j)\big)^j>0 .
\]
Thus \(j\ell_i\) lies in the conditional support. By continuity,
\(H_x(j,j\ell_i)=0\) for \(i=1,2\) and all \(j\in\mathbb N\).
Let \(k_j=\lfloor j\ell_2/\ell_1\rfloor\) and
\(h_x(u)=du+(c+dm)G_x(u)\). Then
\[
  |c|(k_j-j)=|h_x(j\ell_2)-h_x(k_j\ell_1)|
   \le \operatorname{Lip}(h_x)\ell_1 .
\]
Since \(k_j-j\to\infty\), we have \(c=0\). It follows that
\(d(j\ell_1+mG_x(j\ell_1))=0\) for every \(j\in\mathbb N\).
The lower bound on \(\liminf_{u\to\infty}G_x(u)/u\) makes
the factor of \(d\) positive for all sufficiently large \(j\).
Thus \(d=0\), proving positive definiteness.

\paragraph{Step 3. Constant marks.}
If \(v=0\), then \(X_0=mZ_0\) almost surely and
\[
H_x(j,mj)=(c+dm)(j+G_x(mj)).
\]
The factor \(j+G_x(mj)\) is positive for all sufficiently large
\(j\), so zero variance implies \(c+dm=0\). Conversely, the identity
\(X_t=mZ_t\) for all \(t\in\mathbb Z\) gives zero variance for every
\((c,d)^\top\) with \(c+dm=0\). Hence \(\Sigma\) has rank one with range
\(\operatorname{span}\{(1,m)^\top\}\).

\subsection*{Proof of Theorem~\ref{thm:ldp}}

\paragraph{Step 1. Exponential envelope and tail estimates.}
Assume \eqref{eq:deviation-assumptions}. Let
\(\overline Z_t=Z_t(\lambda_+)\) and \(\overline X_t=X_t(\lambda_+)\).
The pairs are independent across time and dominate the observations
under either initialization. Their exponential moments satisfy
\begin{equation}
 \E e^{s(\overline Z_t+\overline X_t)}
   =\exp\{\lambda_+(e^sM_q(s)-1)\}
 \label{eq:envelope}
\end{equation}
whenever \(M_q(s)<\infty\).
We first estimate the contribution of the distant past. For a
nonnegative summable sequence \(a=(a_j)_{j\ge1}\), write
\[
 U_n(a)=\frac1n\sum_{t=1}^n\sum_{j\ge t}a_j X_{t-j},
 \qquad
 a_j^{>r}=a_j\mathbf 1_{\{j>r\}},\quad
 A_r(a)=\sum_{j>r} a_j .
\]
When the past is empty, \(U_n(a)=0\).
In stationarity, set \(d_{n,i}=\sum_{t=1}^n a_{t+i}\) for \(i\ge0\)
and \(B=\sum_{j\ge1}a_j\). Then \(nU_n(a)=\sum_{i\ge0}d_{n,i}X_{-i}\)
with \(d_{n,i}\le B\). If \(B>0\), independence of the upper envelope
and convexity of its log moment generating function give
\[
 \log\E_\pi e^{s nU_n(a)}
 \le \frac{\log\E e^{sB\overline X_0}}{B}\sum_{i\ge0}d_{n,i}=o(n)
 \qquad (0<s\le s_*/B).
\]
The last step uses
\(n^{-1}\sum_i d_{n,i}=n^{-1}\sum_{t=1}^n\sum_{j\ge t}a_j\to0\).
Also \(\log\E e^{s_*L_n}\le C n\) under either initialization, with a
bound of the same form for independent observations of law \(P_1\).
In particular, for each \(\varepsilon>0\),
\begin{equation}
 \limsup_{n\to\infty}\frac1n
 \log\Prob\left(A_r(a)L_n/n+U_n(a^{>r})>\varepsilon\right)
 \le C-\frac{s_*\varepsilon}{2A_r(a)}.
 \label{eq:prehistory}
\end{equation}
Indeed, for \(A_r(a)>0\) set \(c_r=s_*/A_r(a)\). By the union
bound and exponential Markov inequality,
\begin{align*}
 &\Prob\big(A_r(a)L_n/n+U_n(a^{>r})>\varepsilon\big)\\
 &\quad\le e^{-c_r n\varepsilon/2}
           \left(\E e^{s_*L_n}+\E e^{c_r nU_n(a^{>r})}\right).
\end{align*}
The two log expectations are bounded by \(Cn\) and \(o(n)\),
respectively, for fixed \(r\). If \(A_r(a)=0\), the sum in the
event vanishes. The bounds apply under the reference measure as
well, since its prehistory has the prescribed initial law and its
observed block consists of independent observations of law \(P_1\).

For \(V_t=Z_t+X_t\), if \(M_q(s)<\infty\) for every \(s>0\),
then under either initialization and under the independent reference
observations,
\begin{equation}
 \lim_{M\to\infty}\limsup_{n\to\infty}\frac1n
 \log\Prob\left(\frac1n\sum_{t=1}^n V_t
             \mathbf 1_{\{V_t>M\}}>\varepsilon\right)=-\infty .
 \label{eq:tail}
\end{equation}
For the exponential bound, let \(\overline V_t\) be the
independent envelope for \(V_t\), using rate \(\max(\lambda_+,1)\)
to cover the model and reference laws. For each \(s>0\),
\[
 \frac1n\log\Prob\left(\sum_{t=1}^n V_t
                  \mathbf 1_{\{V_t>M\}}>n\varepsilon\right)
 \le -s\varepsilon+\log\E e^{s\overline V_0\mathbf 1_{\{\overline V_0>M\}}}.
\]
For fixed \(s\) the log expectation tends to zero by dominated
convergence and \eqref{eq:envelope}. Letting \(s\to\infty\) proves
\eqref{eq:tail}. Replacing \(V_t\) by \(Z_t\) requires only
\eqref{eq:deviation-assumptions} because the dominating counts are
Poisson.

\paragraph{Step 2. Reference law and likelihood truncation.}
We keep the prescribed prehistory and use an independent marked
Poisson sequence as a reference for the observed block.
Under this law, \(Y_1,\ldots,Y_n\) has distribution
\(P_1^{\otimes n}\) and is independent of the prehistory.
For the reference LDP, extend the block outside \([1,n]\) by
independent \(P_1\) observations on an auxiliary space. The ordinary
empirical process \(\widetilde{\mathcal R}_n\) of this two-sided
independent sequence has good rate
\[
  h(Q)=\lim_{k\to\infty}\frac{1}{k}
           H\left(Q_{1:k}\mid P_1^{\otimes k}\right)
\]
on shift-invariant laws, and \(+\infty\) elsewhere, by the
empirical-process LDP for independent observations
\cite{DonskerVaradhan1976,RassoulAghaSeppalainen2015}.
Here \(Q_{1:k}\) is the marginal on the first \(k\) coordinates.
The periodic empirical process \(\mathcal R_n\) uses only the
observed block, so this auxiliary extension leaves its reference
law unchanged. Use the product metric with a compatible metric
\(d_E\le1\) on \(E\) and weights \(2^{-|j|}\). Pair the shifts with
the same shift index in the two empirical measures. At coordinate
\(j\), at most \(\min(n,|j|)\) of the paired shifts can disagree, so
\[
 d_{\mathrm{BL}}(\mathcal R_n,\widetilde{\mathcal R}_n)
 \le \frac1n\sum_{j\in\Z}2^{-|j|}\min(n,|j|)
 \le \frac1n\sum_{j\in\Z}|j|2^{-|j|}.
\]
This deterministic bound proves exponential equivalence in
\(\mathcal P(E^\Z)\).
The shift-invariant subspace is closed, since the shift is
continuous, and the periodic measures lie in it. Restriction gives
the stated LDP on \(\mathcal P_{\mathrm s}(E^\Z)\).

At a fixed rate \(\lambda>0\), the conditional law of the
aggregate mark given the count is common to \(P_\lambda\) and
\(P_1\). The likelihood ratio for one period therefore comes from
the Poisson count. Given the prehistory, the log likelihood ratio
for the observed block is the sum of the log ratios for its periods. Thus
\[
   \frac{\mathrm dP_\lambda}{\mathrm dP_1}(z,x)
      =e^{1-\lambda}\lambda^z,
   \qquad
   F_n=\sum_{t=1}^n\left(Z_t\log\lambda_t-\lambda_t+1\right).
\]
To approximate \(F_n\) by a functional of the empirical law, we
truncate both the history and the count. For integers \(r,M\ge1\) let
\[
  \lambda_0^{(r)}=\phi\left(\sum_{j=1}^r \alpha_jX_{-j}\right),
  \qquad
  \Phi_{r,M}(Q)=\E_Q\left[
       (Z_0\wedge M)\log\lambda_0^{(r)}-\lambda_0^{(r)}+1
       \right].
\]
This functional is bounded and continuous in the weak topology.
Set \(A_r=\sum_{j>r}\alpha_j\). For \(n\ge r\),
\begin{align}
  \left|\frac{F_n}{n}-\Phi_{r,M}(\mathcal R_n)\right|
   \le C\left(
      \frac{1}{n}\sum_{t=1}^n Z_t\mathbf 1_{\{Z_t>M\}}
      +(1+M)\left(A_r\frac{L_n}{n}+U_n(\alpha^{>r})+\frac rn\right)
      \right).
  \label{eq:likelihood-error}
\end{align}
Here and below constants \(C\) in bounds can depend on the model
parameters. Write \(g(z,\lambda)=z\log\lambda-\lambda+1\) and
\(\lambda_{t,r}^{[n]}=\phi(\sum_{j=1}^r\alpha_jX_{t-j}^{[n]})\).
The uniform bound on \(\log\lambda_t\) and the Lipschitz bound on
\(\log\) over the rate interval give
\[
 |g(Z_t,\lambda_t)-g(Z_t\wedge M,\lambda_{t,r}^{[n]})|
 \le C Z_t\mathbf 1_{\{Z_t>M\}}
       +C(1+M)|\lambda_t-\lambda_{t,r}^{[n]}|.
\]
For \(t>r\) the first \(r\) marks agree with the observed sample.
Thus \(|\lambda_t-\lambda_{t,r}^{[n]}|
\le K\sum_{j>r}\alpha_jX_{t-j}\). Writing \(s=t-j\), we can sum
the observed terms and the prehistory terms separately
\begin{align*}
 \sum_{t=r+1}^n\sum_{j>r}\alpha_jX_{t-j}
 &\le \sum_{j>r}\alpha_j\sum_{s=1}^n X_s
       +\sum_{t=1}^n\sum_{\substack{j>r\\j\ge t}}\alpha_jX_{t-j}\\
 &= A_r L_n+nU_n(\alpha^{>r}).
\end{align*}
For \(t\le r\), the rate difference is at most
\(\lambda_+-\lambda_-\). Summing the one-period bounds and dividing
by \(n\) proves \eqref{eq:likelihood-error}.

Choose integers \(r(M)\to\infty\) with
\((1+M)A_{r(M)}\to0\), and write \(\Phi_M=\Phi_{r(M),M}\).
For fixed \(M\), the term \(r(M)/n\) vanishes as \(n\to\infty\).
By \eqref{eq:prehistory} the probability that the remaining
history error exceeds a fixed threshold has exponent bounded
above by \(C-c/((1+M)A_{r(M)})\) for a constant \(c>0\).
The truncated count term obeys the count version of
\eqref{eq:tail} under the reference law. Thus the event
\[
  B_{n,M}(\varepsilon)
   =\left\{\left|F_n/n-\Phi_M(\mathcal R_n)\right|>\varepsilon\right\}
\]
has
\(\lim_{M\to\infty}\limsup_{n\to\infty}
 n^{-1}\log\Prob_{\rm ref}(B_{n,M}(\varepsilon))=-\infty\).
The prehistory term has the same law under the reference and model
measures. Also \(|F_n|\) and \(n|\Phi_M(\mathcal R_n)|\) are bounded by
\(C(n+\sum_{t=1}^n Z_t)\), uniformly in \(M\).
Writing \(B=B_{n,M}(\varepsilon)\), Cauchy--Schwarz inequality gives, for
\(H_n\in\{F_n,n\Phi_M(\mathcal R_n)\}\),
\[
 \E_{\mathrm{ref}}[e^{H_n}\mathbf 1_B]
 \le \big(\E_{\mathrm{ref}}e^{2C(n+\sum_{t=1}^n Z_t)}\big)^{1/2}
       \Prob_{\mathrm{ref}}(B)^{1/2}
 \le e^{C_1n}\Prob_{\mathrm{ref}}(B)^{1/2}.
\]
The last inequality uses the unit-rate independent Poisson counts
under the reference law. Thus both weighted error terms have
limiting exponent \(-\infty\) as \(M\to\infty\).

\paragraph{Step 3. Exponential change of measure.}
The rate for the model depends on the reference entropy and the
average log likelihood under the candidate law \(Q\). For
\(h(Q)<\infty\), set
\(\Phi(Q)=\E_Q[Z_0\log\lambda_0-\lambda_0+1]\).
The entropy chain rule gives \(h(Q)\ge H(Q_0\mid P_1)\).
The entropy inequality gives \(s_*\E_Q V_0\le
h(Q)+\log\E_{P_1} e^{s_* V_0}\), so the first moment is bounded
on each \(h\)-sublevel. For \(c<\infty\), \(s>0\) and \(M\ge1\)
it also gives
\[
 \sup_{h(Q)\le c}\E_Q[Z_0\mathbf 1_{\{Z_0>M\}}]
 \le \frac{c+\log\E_{P_1}e^{sZ_0\mathbf 1_{\{Z_0>M\}}}}{s}.
\]
Since \(Z_0\) is Poisson under \(P_1\), the log expectation tends
to zero as \(M\to\infty\) for all \(s>0\). Then \(s\to\infty\)
gives uniform integrability on the sublevel.
Applying the Lipschitz estimates to the coordinate
process under \(Q\) shows that \(\Phi_M\to\Phi\) uniformly on these
sublevels. In fact the error is bounded by a constant times
\(\E_Q[Z_0\mathbf 1_{\{Z_0>M\}}]+(1+M)A_{r(M)}\E_Q X_0\).
The bound by \(C(1+\E_Q Z_0)\) and the entropy inequality also give
\begin{equation}
  |\Phi_M(Q)|,\ |\Phi(Q)|\le \tfrac12 h(Q)+C_0
  \quad\text{if }h(Q)<\infty
  \label{eq:entropy-coercivity}
\end{equation}
with \(C_0\) independent of \(M\).

The localized bounds in Varadhan's lemma
\cite[Theorem~4.3.1]{DemboZeitouni2010} apply to reference
expectations weighted by \(e^{n\Phi_M(\mathcal R_n)}\).
Set \(V_{n,M}(A)=\E_{\mathrm{ref}}[e^{n\Phi_M(\mathcal R_n)}
\mathbf 1_{\{\mathcal R_n\in A\}}]\). For closed \(F\) and open \(O\),
\begin{align*}
 \limsup_{n\to\infty}\frac1n\log V_{n,M}(F)
     &\le \sup_{Q\in F}(\Phi_M(Q)-h(Q)),\\
 \liminf_{n\to\infty}\frac1n\log V_{n,M}(O)
     &\ge \sup_{Q\in O}(\Phi_M(Q)-h(Q)).
\end{align*}
For the upper bound, partition the bounded range of \(\Phi_M\)
into closed intervals of length at most \(\delta\). On the part of
\(F\) where \(\Phi_M\in[a,a+\delta]\), the exponent is bounded
by \(a+\delta-\inf_{F\cap\{\Phi_M\in[a,a+\delta]\}}h\) by the
reference LDP. Take the maximum over the intervals and let
\(\delta\downarrow0\). For the lower bound, restrict to the open
set \(O\cap\{\Phi_M>\Phi_M(Q)-\delta\}\) for any \(Q\in O\)
with \(h(Q)<\infty\), and apply the reference lower bound there.
Write \(B=B_{n,M}(\varepsilon)\). On \(B^c\) the weights are
comparable by factors \(e^{\pm n\varepsilon}\). Since \(e^{F_n}\)
is the model density relative to the reference law, for every
measurable set \(A\) we have
\begin{align*}
 \Prob(\mathcal R_n\in A)
 &\le e^{n\varepsilon}V_{n,M}(A)
       +\E_{\mathrm{ref}}[e^{F_n}\mathbf 1_B],\\
 \Prob(\mathcal R_n\in A)
 &\ge e^{-n\varepsilon}
       \left(V_{n,M}(A)
            -\E_{\mathrm{ref}}[e^{n\Phi_M(\mathcal R_n)}\mathbf 1_B]\right).
\end{align*}
For a closed set \(F\), the first inequality gives
\[
 \limsup_{n\to\infty}\frac1n\log\Prob(\mathcal R_n\in F)
 \le \max\left\{\varepsilon-\inf_{Q\in F}(h(Q)-\Phi_M(Q)),\
                 \eta_M(\varepsilon)\right\},
\]
where \(\eta_M(\varepsilon)\) bounds the two weighted bad-set
exponents and tends to \(-\infty\) as \(M\to\infty\).
Write \(m_M=\inf_{Q\in F}(h(Q)-\Phi_M(Q))\) and
\(m=\inf_{Q\in F}(h(Q)-\Phi(Q))\), assigning infinite cost when
\(h=+\infty\). If \(F\) contains no point of finite entropy, both
infima are infinite. Otherwise, for every \(Q\in F\) with
\(h(Q)<\infty\),
\[
  \limsup_{M\to\infty}m_M
     \le \lim_{M\to\infty}\bigl(h(Q)-\Phi_M(Q)\bigr)
     =h(Q)-\Phi(Q).
\]
Taking the infimum gives \(\limsup_{M\to\infty}m_M\le m\).
Choose \(Q_M\in F\) with
\(h(Q_M)-\Phi_M(Q_M)\le m_M+1/M\). By \eqref{eq:entropy-coercivity},
\[
  \tfrac12 h(Q_M)-C_0
      \le h(Q_M)-\Phi_M(Q_M)\le m_M+1/M.
\]
Since \(m_M\) is bounded above, the \(Q_M\) lie in a common entropy
sublevel, on which \(\Phi_M\to\Phi\) uniformly. Hence
\begin{align*}
  m_M&\ge h(Q_M)-\Phi(Q_M)-|\Phi_M(Q_M)-\Phi(Q_M)|-1/M\\
     &\ge m-o(1).
\end{align*}
Thus \(m_M\to m\).
For an open set \(O\ni Q\) with \(h(Q)<\infty\), choose \(M\)
large enough that \(\eta_M(\varepsilon)<\Phi_M(Q)-h(Q)\).
The ratio of the error expectation in the second inequality to
\(V_{n,M}(O)\) tends to zero, since its log divided by \(n\)
has limit superior at most
\(\eta_M(\varepsilon)-(\Phi_M(Q)-h(Q))<0\). Hence
\[
 \liminf_{n\to\infty}\frac1n\log\Prob(\mathcal R_n\in O)
 \ge -\varepsilon+\Phi_M(Q)-h(Q).
\]
Let \(M\to\infty\), optimize over \(Q\in O\), and let
\(\varepsilon\downarrow0\).
The exact weighted expectation is the model probability since
\(e^{F_n}\) is its density. This proves the process-level LDP
with rate \(h-\Phi\). The same coercive bound and uniform convergence
on \(h\)-sublevels give lower semicontinuity and compact sublevels.

\paragraph{Step 4. Conditional entropy representation.}
To write the rate in terms of the model's conditional law, we
express the reference entropy one period at a time. The entropy
chain rule and convergence of conditional entropy along the
increasing finite past give
\[
  h(Q)=\E_Q H\left(Q(Y_0\in\cdot\mid\mathcal H_{-1})\mid P_1\right).
\]
Indeed, with \(\mathcal H_{-1}^{(j)}=
\sigma(Y_{-j},\ldots,Y_{-1})\) and the trivial field for \(j=0\),
the block chain rule and stationarity give
\[
 \frac{1}{k}H(Q_{1:k}\mid P_1^{\otimes k})
 =\frac1k\sum_{j=0}^{k-1}
      \E_Q H\left(Q(Y_0\in\cdot\mid\mathcal H_{-1}^{(j)})\mid P_1\right).
\]
Let \(Q^-\) be the law of the whole past under \(Q\), and
write \(\mathsf Q\) for the joint law of the past and \(Y_0\)
and \(\mathsf P=Q^-\otimes P_1\). On the field \(\mathcal A_j\)
generated by \(Y_{-j},\ldots,Y_{-1},Y_0\), the chain rule gives
\[
 H(\mathsf Q|_{\mathcal A_j}\mid \mathsf P|_{\mathcal A_j})
 =\E_Q H\big(Q(Y_0\in\cdot\mid\mathcal H_{-1}^{(j)})\mid P_1\big),
\]
because the two restricted laws have the same past marginal.
To see convergence to \(H(\mathsf Q\mid\mathsf P)\), let
\(\mathsf M=(\mathsf Q+\mathsf P)/2\) and let \(f\) be any bounded
measurable function of the whole past and \(Y_0\).
Then \(f_j=\E_{\mathsf M}[f\mid\mathcal A_j]\) is uniformly bounded
and converges to \(f\) in \(L^1(\mathsf M)\). Consequently,
\[
 \int f_j\,\mathrm d\mathsf Q-\log\int e^{f_j}\,\mathrm d\mathsf P
 \longrightarrow
 \int f\,\mathrm d\mathsf Q-\log\int e^f\,\mathrm d\mathsf P .
\]
The variational formula for entropy applied on each \(\mathcal A_j\)
and then to the full field shows that the restricted entropies
increase to \(H(\mathsf Q\mid\mathsf P)\). The Ces\`aro average
in the block formula has the same limit, which is the displayed
conditional entropy for the full past by the chain rule.

Write \(\kappa=Q(Y_0\in\cdot\mid\mathcal H_{-1})\).
For \(Q\) with finite first moment, the one-period likelihood ratio
gives
\begin{align*}
 \E_Q H(\kappa\mid P_{\lambda_0})
 &=\E_Q H(\kappa\mid P_1)
     -\E_Q\int\big(z\log\lambda_0-\lambda_0+1\big)\,
                         \kappa(\mathrm d z,\mathrm d x)\\
 &=h(Q)-\Phi(Q).
\end{align*}
The likelihood term is bounded in absolute value by
\(C(1+Z_0)\), so \(\Phi(Q)\) is defined by the same expectation
for every \(Q\) with finite first moment. The equality therefore
also holds when \(h(Q)=+\infty\). This gives \eqref{eq:entropy-rate}.
If the rate is zero, nonnegativity and the equality case for
relative entropy imply \(\kappa=P_{\lambda_0}\) for \(Q\)-almost
every past. Proposition~\ref{prop:stationary} then gives \(Q=\pi\),
and the stationary transition law gives \(\mathcal J(\pi)=0\).

\paragraph{Step 5. Contraction to the count.}
Set \(g_M(Q)=\E_Q(Z_0\wedge M)\) and \(g(Q)=\E_Q Z_0\) on the
finite-rate domain. Each \(g_M\) is bounded and continuous for the
weak topology. For \(c\ge0\), let \(K_c=\{Q:\mathcal J(Q)\le c\}\).
Since \(\mathcal J=h-\Phi\), \eqref{eq:entropy-coercivity} gives
\(h(Q)\le2(c+C_0)\) on \(K_c\). For every \(s>0\) the entropy
bound from Step 3 therefore gives
\begin{align*}
 \sup_{Q\in K_c}|g(Q)-g_M(Q)|
 &\le \sup_{Q\in K_c}\E_Q[Z_0\mathbf 1_{\{Z_0>M\}}]\\
 &\le \frac{2(c+C_0)+\log\E_{P_1}
                 e^{sZ_0\mathbf 1_{\{Z_0>M\}}}}{s}.
\end{align*}
The log expectation tends to zero as \(M\to\infty\), since
\(Z_0\) is Poisson under \(P_1\). Letting \(s\to\infty\) after
\(M\to\infty\) gives uniform convergence of \(g_M\) to \(g\) on
each \(K_c\). In particular, \(g\) is continuous on each \(K_c\).

At the empirical law the error is
\[
 \left|\frac{N_n}{n}-g_M(\mathcal R_n)\right|
 =\frac1n\sum_{t=1}^n(Z_t-M)_+
 \le\frac1n\sum_{t=1}^n Z_t\mathbf 1_{\{Z_t>M\}}.
\]
The count version of \eqref{eq:tail} gives, for every \(\varepsilon>0\),
\[
 \lim_{M\to\infty}\limsup_{n\to\infty}\frac1n
     \log\Prob_\star\left(
         \left|\frac{N_n}{n}-g_M(\mathcal R_n)\right|>\varepsilon
                    \right)=-\infty .
\]
These two approximation bounds allow the extended contraction
principle \cite[Theorem~4.2.23]{DemboZeitouni2010} to be applied
to the LDP for \(\mathcal R_n\). The resulting good rate is
\[
 I_Z(z)=\inf_{\substack{\mathcal J(Q)<\infty\\g(Q)=z}}\mathcal J(Q),
\]
as in \eqref{eq:count-ldp}.

Since \(g(\pi)=\mu\) and \(\mathcal J(\pi)=0\), we have
\(I_Z(\mu)=0\). Conversely, if \(I_Z(z)=0\), choose \(Q_j\in K_1\)
with \(g(Q_j)=z\) and \(\mathcal J(Q_j)\le1/j\). Compactness of
\(K_1\) gives a convergent subsequence \(Q_{j_k}\Rightarrow Q_*\).
Lower semicontinuity of \(\mathcal J\) and continuity of \(g\) on
\(K_1\) yield
\[
 0\le\mathcal J(Q_*)\le\liminf_{k\to\infty}\mathcal J(Q_{j_k})=0,
 \qquad
 g(Q_*)=\lim_{k\to\infty}g(Q_{j_k})=z.
\]
The unique zero of \(\mathcal J\) is \(\pi\), so \(z=\mu\).

\subsection*{Proof of Theorem~\ref{thm:joint-ldp}}

\paragraph{Step 1. Joint contraction.}
Set \(g_M(Q)=\E_Q[(Z_0\wedge M,X_0\wedge M)^\top]\) and
\(g(Q)=\E_QY_0\) on the finite-rate domain. Each \(g_M\) is bounded
and continuous. Write \(V_t=Z_t+X_t\) and
\(K_c=\{Q:\mathcal J(Q)\le c\}\). On \(K_c\), the bound
\eqref{eq:entropy-coercivity} gives \(h(Q)\le2(c+C_0)\). Therefore
the entropy inequality yields, for \(s>0\),
\begin{align*}
 \sup_{Q\in K_c}\lVert g_M(Q)-g(Q)\rVert
 &\le \sup_{Q\in K_c}\E_Q[V_0\mathbf 1_{\{V_0>M\}}]\\
 &\le \frac{2(c+C_0)+\log\E_{P_1}
                  e^{sV_0\mathbf 1_{\{V_0>M\}}}}{s}.
\end{align*}
The log expectation tends to zero as \(M\to\infty\) for every
\(s>0\) by the exponential mark moments. Letting \(s\to\infty\)
after \(M\to\infty\) gives uniform convergence on \(K_c\), so \(g\)
is continuous there.

For the empirical law,
\[
 \frac{S_n}{n}-g_M(\mathcal R_n)
   =\frac1n\sum_{t=1}^n
     \begin{pmatrix}(Z_t-M)_+\\ (X_t-M)_+\end{pmatrix},\qquad
 \left\lVert\frac{S_n}{n}-g_M(\mathcal R_n)\right\rVert
 \le \frac1n\sum_{t=1}^n V_t\mathbf 1_{\{V_t>M\}} .
\]
By \eqref{eq:tail}, for each \(\varepsilon>0\),
\[
 \lim_{M\to\infty}\limsup_{n\to\infty}\frac1n
 \log\Prob_\star\left(
    \left\lVert\frac{S_n}{n}-g_M(\mathcal R_n)\right\rVert>\varepsilon
                  \right)=-\infty .
\]
The extended contraction principle
\cite[Theorem~4.2.23]{DemboZeitouni2010} gives the good rate
\eqref{eq:joint-ldp}. Since \(g(\pi)=\theta\) and
\(\mathcal J(\pi)=0\), we have \(I(\theta)=0\).
If \(I(y)=0\), choose \(Q_j\in K_1\) with \(g(Q_j)=y\) and
\(\mathcal J(Q_j)\le1/j\). Along a convergent subsequence
\(Q_{j_k}\Rightarrow Q_*\) in \(K_1\),
\[
 0\le\mathcal J(Q_*)\le\liminf_{k\to\infty}\mathcal J(Q_{j_k})=0,
 \qquad g(Q_*)=\lim_{k\to\infty}g(Q_{j_k})=y.
\]
Hence \(Q_*=\pi\) by uniqueness of the zero of \(\mathcal J\), so
\(y=\theta\).

\paragraph{Step 2. Pressure and duality.}
To obtain \eqref{eq:pressure}, apply Varadhan's lemma to the
joint LDP and the linear function \(y\mapsto v^\top y\). The
exponential tail condition follows from
\[
  \E\left[e^{v^\top S_n}\mathbf 1_{\{v^\top S_n>nM\}}\right]
   \le e^{-nM}\E\exp\left(2\lVert v\rVert\sum_{t=1}^n V_t\right),
\]
whose log divided by \(n\) is bounded above by \(-M\) plus a
finite constant from \eqref{eq:envelope}. This yields
\[
\Lambda(v)=\sup_y(v^\top y-I(y)),
\]
which equals
\eqref{eq:pressure} by \eqref{eq:joint-ldp}. The specific entropy
\(h\) is convex by convexity of block relative entropy, and
\(\Phi\) is affine on its finite domain. Thus \(\mathcal J\) is convex. If \(Q_1,Q_2\) have finite
costs and \(g(Q_i)=y_i\), then \(Q_\gamma=\gamma Q_1+(1-\gamma)Q_2\)
has mean \(\gamma y_1+(1-\gamma)y_2\) and cost at most
\(\gamma\mathcal J(Q_1)+(1-\gamma)\mathcal J(Q_2)\) for
\(\gamma\in[0,1]\). Taking the infimum over \(Q_1,Q_2\) proves
convexity of \(I\). The rate \(I\) is lower semicontinuous by
goodness and proper since \(I(\theta)=0\).
As \(\Lambda=I^*\), convex biconjugacy gives \(I=\Lambda^*\).

\subsection*{Proof of Theorem~\ref{thm:mdp}}

\paragraph{Step 1. Martingale approximation at the moderate scale.}
Use \(D_{t,l}\) and \(D_t\) from the projection identity
\eqref{eq:projection}. Let \(V_t=Z_t+X_t\).
The bound \(\lVert f_x(z,u)\rVert\le C(z+u)\) and
\(\E[V_t\mid\F_{t-1}]=(1+m)\lambda_t\le(1+m)\lambda_+\) give
\[
 \lVert D_t\rVert
 \le C\big(V_t+\E[V_t\mid\F_{t-1}]\big)\le C_1(1+V_t).
\]
The dominating variable \(\overline V_t=\overline Z_t+\overline X_t\)
is independent of \(\F_{t-1}\). Choose \(s_0>0\) with \(C_1s_0\le s_*\).
Then \(\E[e^{s_0\lVert D_t\rVert}\mid\F_{t-1}]
 \le e^{C_1s_0}\E e^{C_1s_0\overline V_0}\) by
\eqref{eq:envelope}. Thus for some \(C_0<\infty\),
\begin{equation}
 \sup_{t\ge1}\E[e^{s_0\lVert D_t\rVert}\mid\F_{t-1}]\le C_0
 \quad\text{almost surely}.
 \label{eq:increment-moments}
\end{equation}

The remote past of the innovations is trivial and \(S_n\) is
square-integrable, so the projection expansion yields
\[
 S_n-\E S_n = M_n + \sum_{t\le n} E_{n,t},
 \qquad
 M_n=\sum_{t=1}^n D_t,
 \qquad
 E_{n,t}=
 \begin{cases}
 P_t S_n,&t\le0,\\
 D_{t,n-t}-D_t,&1\le t\le n.
 \end{cases}
\]
The past part of the sum is interpreted in \(L^2\), and is zero
for empty-history initialization. Define the deterministic weights
\[
 \eta_{n,t}=
 \begin{cases}
 \sum_{k=1}^n R_{k-t},&t\le0,\\
 \sum_{j>n-t}R_j,&1\le t\le n .
 \end{cases}
\]
For \(1\le t\le n\), subtracting the full projection from the
finite-horizon one gives
\[
 E_{n,t}
 =-\sum_{j>n-t}
  \left(H_{\xi_{t-1},j}(X_t)
       -\E[H_{\xi_{t-1},j}(X_t)\mid\F_{t-1}]\right).
\]
Using \(\lVert H_{x,j}(u)\rVert\le C R_j u\) and
\(\E[X_t\mid\F_{t-1}]=m\lambda_t\le m\lambda_+\), we obtain
\[
 \lVert E_{n,t}\rVert
 \le C\sum_{j>n-t} R_j\big(X_t+\E[X_t\mid\F_{t-1}]\big)
 \le C\eta_{n,t}(X_t+m\lambda_+).
\]
For \(t\le0\) in stationarity, the resampled mark \(X_t'\) has
conditional mean \(m\lambda_t\) given \(\F_t\), since the replacement
uses the same past and an independent innovation. Thus
\(\E[|X_t-X_t'|\mid\F_t]\le X_t+m\lambda_+\). Summing
\eqref{eq:single-innovation} over the observed periods gives
\begin{align*}
 \lVert P_t S_n\rVert
 &\le\sum_{k=1}^n\lVert P_tY_k\rVert\\
 &\le (1+m^{-1})(X_t+m\lambda_+)\sum_{k=1}^n R_{k-t}
 \le C\eta_{n,t}(X_t+m\lambda_+).
\end{align*}
For an empty history \(P_tS_n=0\) when \(t\le0\). Consequently
\(\lVert E_{n,t}\rVert\le C\eta_{n,t}(1+X_t)\) in both ranges.

Let \(R_*=\sum_{j\ge0}R_j\), so \(\eta_{n,t}\le R_*\).
Conditionally on \(\F_{t-1}\), the envelope gives uniform
exponential moments for \(1+X_t\) at some positive argument.
Using the error bound above, choose \(\lVert a\rVert\) small enough
that \(C\lVert a\rVert R_*\) is less than that argument. It follows
that
\[
 \E[(a^\top E_{n,t})^2 e^{|a^\top E_{n,t}|}\mid\F_{t-1}]
 \le C_1\lVert a\rVert^2\eta_{n,t}^2.
\]
Because \(\E[E_{n,t}\mid\F_{t-1}]=0\), the inequality
\(|e^v-1-v|\le v^2e^{|v|}/2\) now gives, uniformly in \(n,t\),
\[
 \log\E[e^{a^\top E_{n,t}}\mid\F_{t-1}]
    \le C\lVert a\rVert^2\eta_{n,t}^2 .
\]
Ces\`aro convergence applies to both ranges of the weights,
since the tails of \(R\) tend to zero. Explicitly,
\begin{align*}
 \frac1n\sum_{t=1}^n\eta_{n,t}^2
 &=\frac1n\sum_{k=0}^{n-1}\left(\sum_{j>k}R_j\right)^2
   \longrightarrow 0,\\
 \frac1n\sum_{t\le0}\eta_{n,t}^2
 &\le \frac{R_*}{n}\sum_{k=1}^n\sum_{j\ge k}R_j
   \longrightarrow 0.
\end{align*} 
For integers \(r\le k\le n\), let \(U_{r,k}=\sum_{t=r}^kE_{n,t}\)
and put \(U_{r,r-1}=0\). Since \(U_{r,k-1}\) is
\(\F_{k-1}\)-measurable, the conditional exponential bound yields
\begin{align*}
 \E e^{a^\top U_{r,k}}
 &=\E\left[e^{a^\top U_{r,k-1}}
          \E(e^{a^\top E_{n,k}}\mid\F_{k-1})\right]\\
 &\le e^{C\lVert a\rVert^2\eta_{n,k}^2}\,
               \E e^{a^\top U_{r,k-1}} .
\end{align*}
Iteration gives
\(\E e^{a^\top U_{r,n}}\le
  \exp(C\lVert a\rVert^2\sum_{t=r}^n\eta_{n,t}^2)\).
As \(r\to-\infty\), \(U_{r,n}\) converges in \(L^2\) to
\(S_n-\E S_n-M_n\) by the projection expansion. Along an almost
surely convergent subsequence, Fatou's lemma gives
\[
 \log\E e^{a^\top(S_n-\E S_n-M_n)}
 \le C\lVert a\rVert^2\sum_{t\le n}\eta_{n,t}^2 .
\]
Write \(E_n=S_n-\E S_n-M_n\). If \(\lVert E_n\rVert>\varepsilon c_n\),
then some signed coordinate exceeds \(\varepsilon c_n/\sqrt2\).
For each of the four signed coordinates, use
\(a=(Lc_n/n)e_i\) or \(a=-(Lc_n/n)e_i\) in the exponential moment
bound. Markov's inequality and the union bound give, for fixed
\(L>0\) and all sufficiently large \(n\),
\[
 \Prob(\lVert E_n\rVert>\varepsilon c_n)
 \le 4\exp\left\{-\frac{L\varepsilon}{\sqrt2}\frac{c_n^2}{n}
            + C L^2\frac{c_n^2}{n^2}\sum_{t\le n}\eta_{n,t}^2
       \right\}.
\]
Taking logs and multiplying by \(n/c_n^2\) gives a limit superior
of at most \(-L\varepsilon/\sqrt2\), since
\(c_n^2/n\to\infty\) and \(n^{-1}\sum_{t\le n}\eta_{n,t}^2\to0\).
Letting \(L\to\infty\) proves exponential equivalence at the
moderate speed.

\paragraph{Step 2. Concentration of the conditional covariance.}
For a history \(x\), let \(\Gamma(x)\) be the covariance of
\(f_x(Y_1)\) under the transition from \(x\), and let
\(\Gamma_l(x)\) use \(f_{x,l}\) in its place. The conditional
covariance of \(D_t\) given \(\F_{t-1}\) is
\(\Gamma(\xi_{t-1})\). For any square-integrable vectors \(U,V\) on a common space,
write \(U_c=U-\E U\) and \(V_c=V-\E V\). Expanding
\(U_cU_c^\top-V_cV_c^\top\) and applying Cauchy--Schwarz inequality gives
\[
 \lVert\Cov(U,U)-\Cov(V,V)\rVert
 \le(\lVert U_c\rVert_2+\lVert V_c\rVert_2)
                     \lVert U_c-V_c\rVert_2
 \le(\lVert U\rVert_2+\lVert V\rVert_2)\lVert U-V\rVert_2 .
\]
For \(U=f_x(Y_1)\) and \(V=f_{x,l}(Y_1)\) under the transition
from \(x\), their \(L^2\) norms are uniformly bounded by
\eqref{eq:envelope}. Also
\(\lVert U-V\rVert_2\le C\lVert X_1\rVert_2\sum_{k>l}R_k\)
by the response bound. Consequently
\begin{equation}
 \sup_x\lVert\Gamma(x)-\Gamma_l(x)\rVert
 \le C\sum_{k>l}R_k .
 \label{eq:gamma-horizon}
\end{equation}

For fixed \(l\) define \(a^{(l)}_j=\sum_{k=0}^l\alpha_{j+k}\)
and \(\delta_l(x,x')=\sum_j a^{(l)}_j|x_j-x'_j|\).
The weights \(a^{(l)}\) are summable for every fixed \(l\).
Apply \eqref{eq:response} first to \(T(x,u),T(x',u)\) and then
to \(T(x,0),T(x',0)\). In both pairs the old discrepancy
\(|x_j-x'_j|\) lies at position \(j+1\) of the updated history.
Thus
\begin{align*}
 \lVert H_{x,k}(u)-H_{x',k}(u)\rVert
 &\le 2(1+m^{-1})\sum_{i=1}^k R_{k-i}
                        \sum_{j\ge1} b_{i+j}|x_j-x'_j|,\\
 \lVert f_{x,l}(y)-f_{x',l}(y)\rVert
 &\le C\sum_{i=1}^l\sum_{j\ge1}\alpha_{i+j}|x_j-x'_j|
 \le C\delta_l(x,x').
\end{align*}
The second line sums over \(k\le l\) and uses \(\sum_k R_k<\infty\).
The response bound with only the newest mark changed gives
\(\lVert H_{x,k}(u)-H_{x,k}(u')\rVert
 \le (1+m^{-1})R_k|u-u'|\), so \(f_{x,l}\) is Lipschitz in \(y\)
with a uniform constant.

Now couple \(Y\) and \(Y'\), the first observations from \(x\) and
\(x'\), using the same Poisson innovation. Their rates satisfy
\(|\lambda-\lambda'|\le K\delta_l(x,x')\). Setting
\(d_\lambda=|\lambda-\lambda'|\), the compound Poisson strip
has count mean and variance \(d_\lambda\), and aggregate mark
mean \(md_\lambda\) and variance \(m_2d_\lambda\). Hence
\[
 \E\lVert Y-Y'\rVert^2
 =(1+m_2)d_\lambda+(1+m^2)d_\lambda^2
 \le C\,d_\lambda ,
\]
using boundedness of the rates. Splitting the \(L^2\) difference
between \(f_{x,l}(Y)\) and \(f_{x',l}(Y')\) at \(f_{x',l}(Y)\)
bounds it by \(C(\delta_l(x,x')+\sqrt{\delta_l(x,x')})\).
The covariance inequality above, with the uniform second moments,
therefore gives
\begin{equation}
 \lVert\Gamma_l(x)-\Gamma_l(x')\rVert
 \le C\big(\delta_l(x,x')+\sqrt{\delta_l(x,x')}\big).
 \label{eq:gamma-continuity}
\end{equation}

Let \(\xi_{t-1}^{(r)}\) keep the first \(r\) coordinates of the
history and set the rest to zero. Let \(\Gamma_{l,r}\) be \(\Gamma_l\)
evaluated on this truncated history. Viewed on \(E^\Z\), it is
bounded and continuous. For \(t>r\), the first \(r\) past observations
lie in the observed block and agree with the corresponding observations
in the periodic sample. For \(n>r\), splitting the omitted coordinates
at \(t-j=0\) gives
\begin{align*}
 \frac1n\sum_{t=r+1}^n\delta_l(\xi_{t-1},\xi_{t-1}^{(r)})
 &=\frac1n\sum_{t=r+1}^n\sum_{r<j<t}a^{(l)}_jX_{t-j}
   +\frac1n\sum_{t=r+1}^n\sum_{j\ge t}a^{(l)}_jX_{t-j}\\
 &\le A_r(a^{(l)})\frac{L_n}{n}+U_n((a^{(l)})^{>r})
   =:\Delta_{n,l,r}.
\end{align*}
For each observed index, the coefficient in the first sum is at most
\(A_r(a^{(l)})\). The second sum uses only prehistory marks. By
Cauchy--Schwarz inequality,
\[
 \frac1n\sum_{t=r+1}^n\sqrt{\delta_l(\xi_{t-1},\xi_{t-1}^{(r)})}
 \le \left(\frac1n\sum_{t=r+1}^n
          \delta_l(\xi_{t-1},\xi_{t-1}^{(r)})\right)^{1/2}
 \le \sqrt{\Delta_{n,l,r}} .
\]
The first \(r\) shifts contribute \(\mathcal O(r/n)\) by boundedness of
\(\Gamma_l\) and \(\Gamma_{l,r}\). Combining these bounds with
\eqref{eq:gamma-horizon} and \eqref{eq:gamma-continuity} gives
\[
 \left\lVert\frac1n\sum_{t=1}^n\Gamma(\xi_{t-1})
                    -\int\Gamma_{l,r}\,\mathrm d\mathcal R_n\right\rVert
 \le C\left(\sum_{k>l}R_k+\Delta_{n,l,r}
                 +\sqrt{\Delta_{n,l,r}}+\frac rn\right).
\]
Let \(G_{l,r}(Q)=\int\Gamma_{l,r}\,\mathrm dQ\) and
\(\overline\Gamma=\E_\pi\Gamma(\xi_0)\). Put
\(D_{l,r}=A_r(a^{(l)})\E_\pi X_0\), which is the expected
\(\delta_l\)-distance between the stationary history and its
truncation after \(r\) coordinates. By \eqref{eq:gamma-horizon},
\eqref{eq:gamma-continuity}, and Jensen's inequality,
\[
 \lVert G_{l,r}(\pi)-\overline\Gamma\rVert
 \le C\left(\sum_{k>l}R_k+D_{l,r}+\sqrt{D_{l,r}}\right).
\]
Fix \(\varepsilon>0\). Choose \(l\) and then \(r\) large enough
that this bound is below \(\varepsilon/3\). With \(l\) fixed
large, the sample approximation error exceeds \(\varepsilon/3\)
only if \(\Delta_{n,l,r}\) exceeds some fixed positive threshold
for sufficiently large \(n\). Enlarging \(r\) if needed,
\eqref{eq:prehistory} makes the limiting exponent of that
probability strictly negative.

Since \(G_{l,r}\) is continuous, the set
\(F_\varepsilon=\{Q:\lVert G_{l,r}(Q)-G_{l,r}(\pi)\rVert
\ge\varepsilon/3\}\) is closed and excludes \(\pi\). Goodness of
\(\mathcal J\) and uniqueness of its zero imply
\(\inf_{F_\varepsilon}\mathcal J>0\), so the empirical-process LDP gives
\[
 \limsup_{n\to\infty}\frac1n
   \log\Prob(\mathcal R_n\in F_\varepsilon)
 \le -\inf_{F_\varepsilon}\mathcal J<0 .
\]
The triangle inequality bounds the event of error greater than
\(\varepsilon\) by the union of the sample approximation event
and \(\{\mathcal R_n\in F_\varepsilon\}\). Thus there is
\(a_\varepsilon>0\) such that, under either initialization,
\begin{equation}
 \Prob\left(\left\lVert \frac1n\sum_{t=1}^n\Gamma(\xi_{t-1})
                   -\E_\pi\Gamma(\xi_0)\right\rVert>\varepsilon\right)
 \le e^{-a_\varepsilon n}
 \label{eq:covariance-concentration}
\end{equation}
for all sufficiently large \(n\).

In stationarity, \eqref{eq:covariance} and conditional expectation
give \(\E_\pi\Gamma(\xi_0)=\E_\pi[D_0D_0^\top]=\Sigma\).

\paragraph{Step 3. Moderate deviations of the martingale.}
We use the conditional log moment generating function of the
martingale increments to obtain the quadratic rate. Let
\(\epsilon_n=c_n/n\), \(s_n=n\epsilon_n^2=c_n^2/n\), and
fix \(u\in\R^2\). For \(v\in\R^2\) define
\(\psi_t(v)=\log\E[\exp(v^\top D_t)\mid\F_{t-1}]\).
The linear term in the exponential expansion has conditional mean
zero. The conditional second moment gives
\[
  \E[e^{v^\top D_t}\mid\F_{t-1}]
    =1+\tfrac12 v^\top\Gamma(\xi_{t-1})v+r_t(v),
\]
where the scalar Taylor remainder satisfies
\[
  |r_t(v)|
  \le \frac{\lVert v\rVert^3}{6}
      \E[\lVert D_t\rVert^3 e^{\lVert v\rVert\lVert D_t\rVert}
                  \mid\F_{t-1}]
  \le C\lVert v\rVert^3 .
\]
The last bound follows from \eqref{eq:increment-moments} for
\(\lVert v\rVert\le s\), with any fixed \(s\in(0,s_0)\), since
\(x^3e^{sx}\le C e^{s_0x}\) for \(x\ge0\).
The conditional second moments are also uniformly bounded.
Applying \(\log(1+x)=x+\mathcal O(x^2)\) to the terms after the
constant \(1\), which are \(\mathcal O(\lVert v\rVert^2)\), gives
\begin{equation}
  \psi_t(v)=\tfrac12 v^\top\Gamma(\xi_{t-1})v
                +\mathcal O(\lVert v\rVert^3)
  \label{eq:cumulant-taylor}
\end{equation}
uniformly in \(t\) and the histories for \(v\) near zero.

For each \(n\), the exponential martingale has terminal value
\[
  \mathcal L_n(u)=
   \exp\left\{\epsilon_n u^\top M_n-\sum_{t=1}^n
                         \psi_t(\epsilon_n u)\right\}
\]
For sufficiently large \(n\), each factor
\(e^{\epsilon_n u^\top D_t-\psi_t(\epsilon_n u)}\) has conditional
expectation one given \(\F_{t-1}\), so \(\E\mathcal L_n(u)=1\).
Moreover,
\[
 \mathcal L_n(u)^2
 =\mathcal L_n(2u)
   \exp\left\{\sum_{t=1}^n
        [\psi_t(2\epsilon_n u)-2\psi_t(\epsilon_n u)]\right\}
 \le e^{C_u s_n}\mathcal L_n(2u)
\]
by \eqref{eq:cumulant-taylor} and boundedness of \(\Gamma\).
Taking expectations gives \(\E[\mathcal L_n(u)^2]\le e^{C_u s_n}\).
Define
\[
 G_{n,\varepsilon}=
 \left\{\left\lVert n^{-1}\sum_{t=1}^n\Gamma(\xi_{t-1})
                                    -\Sigma\right\rVert\le\varepsilon\right\},
 \qquad \frac{\mathrm d\mathbb Q_{n,u}}{\mathrm d\Prob}=\mathcal L_n(u).
\]
By Cauchy--Schwarz inequality and \eqref{eq:covariance-concentration},
\[
 \mathbb Q_{n,u}(G_{n,\varepsilon}^c)
 \le \big(\E[\mathcal L_n(u)^2]\big)^{1/2}
       \Prob(G_{n,\varepsilon}^c)^{1/2}
 \le \exp(C_u s_n/2-a_\varepsilon n/2).
\]
Set \(A_n=\sum_{t=1}^n\psi_t(\epsilon_n u)\) and
\(c(u)=u^\top\Sigma u/2\). On \(G_{n,\varepsilon}\),
\(|A_n/s_n-c(u)|\le d_n\), where
\(d_n=\varepsilon\lVert u\rVert^2/2+C_u\epsilon_n\).
On the whole space \(|A_n|\le C_u s_n\) by
\eqref{eq:cumulant-taylor}, with \(C_u\) enlarged if needed.
The identity \(e^{\epsilon_n u^\top M_n}=\mathcal L_n(u)e^{A_n}\)
then gives the bounds
\begin{align*}
 \E e^{\epsilon_n u^\top M_n}
 &\ge e^{s_n(c(u)-d_n)}\,\mathbb Q_{n,u}(G_{n,\varepsilon}),\\
 \E e^{\epsilon_n u^\top M_n}
 &\le e^{s_n(c(u)+d_n)}
      +e^{C_us_n}\,\mathbb Q_{n,u}(G_{n,\varepsilon}^{c}).
\end{align*}
Since \(s_n=o(n)\), the preceding bound on
\(\mathbb Q_{n,u}(G_{n,\varepsilon}^c)\) makes the last term
superexponentially small at speed \(s_n\). Taking logarithms,
dividing by \(s_n\), and letting \(\varepsilon\downarrow0\) gives
\[
  \lim_{n\to\infty}\frac1{s_n}
      \log\E e^{\epsilon_n u^\top M_n}
   =\tfrac12 u^\top\Sigma u,\qquad u\in\R^2.
\]
The G\"artner--Ellis theorem
\cite[Theorem~2.3.6]{DemboZeitouni2010} applies to the finite
differentiable limit on \(\R^2\). To compute its convex conjugate,
write \(\Sigma=O\operatorname{diag}(d_1,d_2)O^\top\) with \(O\)
orthogonal and \(d_i\ge0\). For \(\widetilde y=O^\top y\) and
\(w=O^\top u\),
\[
 \sup_{u\in\R^2}\left(u^\top y-\tfrac12 u^\top\Sigma u\right)
 =\sum_{i=1}^2\sup_{w_i\in\R}
       \left(w_i\widetilde y_i-\tfrac12 d_i w_i^2\right).
\]
For a positive eigenvalue the maximum occurs at
\(w_i=\widetilde y_i/d_i\), and the scalar supremum in all
cases is
\[
 \sup_{w_i\in\R}\left(w_i\widetilde y_i-\tfrac12d_iw_i^2\right)
 =
 \begin{cases}
   \widetilde y_i^2/(2d_i), & d_i>0,\\
   0, & d_i=0,\ \widetilde y_i=0,\\
   +\infty, & d_i=0,\ \widetilde y_i\ne0 .
 \end{cases}
\]
The supremum is finite exactly when \(y\in\operatorname{Ran}(\Sigma)\).
There it is \(\tfrac12\sum_{d_i>0}\widetilde y_i^2/d_i
=\tfrac12 y^\top\Sigma^\dagger y\), which proves \eqref{eq:mdp}.
The exponential equivalence proved above transfers the LDP to
\((S_n-\E S_n)/c_n\).

\paragraph{Step 4. Stationary centering and marginal rates.}
For an empty history, \(\E_\pi S_n=n\theta\) and
\eqref{eq:empty-bound} give
\[
 \left\|\frac{S_n^\varnothing-n\theta}{c_n}
       -\frac{S_n^\varnothing-\E_\varnothing S_n}{c_n}\right\|
 =\frac{\lVert\E_\varnothing S_n-\E_\pi S_n\rVert}{c_n}
 \le \frac{(1+m)\mu Km}{1-\rho}\frac{B_n}{c_n}
 \longrightarrow0
\]
under \eqref{eq:mdp-centering-tail}. The bound is deterministic,
so for each \(\varepsilon>0\) the probability of a difference
larger than \(\varepsilon\) is zero for all sufficiently large \(n\).
Exponential equivalence transfers the MDP to stationary-mean
centering at speed \(s_n=c_n^2/n\).

To obtain the marginal rates, diagonalizing \(\Sigma\) gives
\(J(y)=\inf_{\Sigma^{1/2}u=y}\lVert u\rVert^2/2\), with the
infimum of an empty set taken to be \(+\infty\).
The contraction principle therefore yields
\[
 J_i(z)=\inf_{y:\,y_i=z}J(y)
       =\inf_{u:\,e_i^\top\Sigma^{1/2}u=z}\frac{\lVert u\rVert^2}{2}.
\]
Proposition~\ref{prop:rank} gives \(\Sigma_{ii}>0\) under
\eqref{eq:deviation-assumptions}. Every feasible \(u\) satisfies
\(z^2\le\lVert\Sigma^{1/2}e_i\rVert^2\lVert u\rVert^2
=\Sigma_{ii}\lVert u\rVert^2\). The vector
\(u=z\Sigma^{1/2}e_i/\Sigma_{ii}\) is feasible and has squared
norm \(z^2/\Sigma_{ii}\), so \(J_i(z)=z^2/(2\Sigma_{ii})\).

\subsection*{Proof of Corollary~\ref{cor:affine}}

For an affine rate, the mean rate and the effects of the time-zero
innovation follow from linear relations. Taking expectations in
\eqref{eq:model} gives
\(\mu=\nu+mA\mu\).
Let \(\varepsilon_0=Z_0-\lambda_0\) and \(\eta_0=X_0-mZ_0\).
Conditionally on \(\F_{-1}\), \(\varepsilon_0\) has variance
\(\lambda_0\). Conditionally on \(\F_{-1}\) and \(Z_0\), the variable
\(\eta_0\) has mean zero and variance \(vZ_0\). Hence
\begin{equation}
  \E[\varepsilon_0^2\mid\F_{-1}]=\lambda_0,\qquad
  \E[\eta_0^2\mid\F_{-1}]=v\lambda_0,\qquad
  \E[\varepsilon_0\eta_0\mid\F_{-1}]=0 .
  \label{eq:affine-innovations}
\end{equation}

Write \(D_0=(D_0^Z,D_0^X)^\top\).
The time-zero projections are \(P_0 Z_0=\varepsilon_0\) and
\(P_0 X_0=m\varepsilon_0+\eta_0\). For \(k\ge1\), the tower property and
\eqref{eq:model} give
\[
  P_0 Z_k=P_0\lambda_k=\sum_{j=1}^{k}\alpha_j P_0 X_{k-j},
  \qquad P_0 X_k=mP_0 Z_k.
\]
The convolution defining \(\lambda_k\) converges in \(L^2\) by
stationarity and \(A<\infty\), and \(P_0 X_{k-j}=0\) if \(j>k\).
Moreover,
\(\sum_{k=1}^{\infty}\sum_{j=1}^{k}\alpha_j\lVert P_0 X_{k-j}\rVert_2
=A\sum_{i=0}^{\infty}\lVert P_0 X_i\rVert_2<\infty\) by
\eqref{eq:hannan}. Summing the projection identities gives
\[
  D_0^Z=\varepsilon_0+AD_0^X,\qquad
  D_0^X=mD_0^Z+\eta_0 .
\]
Solving the two equations, we obtain
\[
  D_0=\frac{1}{1-mA}
       \begin{pmatrix}
         \varepsilon_0+A\eta_0\\
         m\varepsilon_0+\eta_0
       \end{pmatrix}.
\]
By \eqref{eq:affine-innovations},
\(\E[(\varepsilon_0,\eta_0)^\top(\varepsilon_0,\eta_0)]
=\mu\,\operatorname{diag}(1,v)\). Hence \eqref{eq:covariance} gives
\[
 \Sigma=\frac{\mu}{(1-mA)^2}
 \begin{pmatrix}1&A\\m&1\end{pmatrix}
 \begin{pmatrix}1&0\\0&v\end{pmatrix}
 \begin{pmatrix}1&m\\A&1\end{pmatrix}
 =\frac{\nu}{(1-mA)^3}
 \begin{pmatrix}1+A^2v&m+Av\\m+Av&m_2\end{pmatrix}.
\]
This proves \eqref{eq:affine-covariance}. The factorization gives
\(\det\Sigma=\mu^2v/(1-mA)^2=\nu^2v/(1-mA)^4\), in agreement
with Proposition~\ref{prop:rank}.

\begingroup
\small
\bibliographystyle{alpha}
\bibliography{bibtex}

@book{DemboZeitouni2010,
  author    = {Dembo, Amir and Zeitouni, Ofer},
  title     = {Large Deviations Techniques and Applications},
  series    = {Stochastic Modelling and Applied Probability},
  volume    = {38},
  edition   = {Second},
  publisher = {Springer},
  address   = {Berlin},
  year      = {2010},
  doi       = {10.1007/978-3-642-03311-7}
}

@article{DonskerVaradhan1976,
  author  = {Donsker, Monroe D. and Varadhan, S. R. Srinivasa},
  title   = {Asymptotic evaluation of certain {Markov} process expectations for large time {III}},
  journal = {Communications on Pure and Applied Mathematics},
  year    = {1976},
  volume  = {29},
  number  = {4},
  pages   = {389--461},
  doi     = {10.1002/cpa.3160290405}
}

@article{DoukhanWintenberger2008,
  author = {Doukhan, Paul and Wintenberger, Olivier},
  title = {Weakly dependent chains with infinite memory},
  journal = {Stochastic Processes and their Applications},
  year = {2008},
  volume = {118},
  number = {11},
  pages = {1997--2013},
  doi = {10.1016/j.spa.2007.12.004}
}

@article{FokianosRahbekTjostheim2009,
  author = {Fokianos, Konstantinos and Rahbek, Anders and Tj{\o}stheim, Dag},
  title = {Poisson autoregression},
  journal = {Journal of the American Statistical Association},
  year = {2009},
  volume = {104},
  number = {488},
  pages = {1430--1439},
  doi = {10.1198/jasa.2009.tm08270}
}

@article{GoncalvesMendesLopesSilva2015,
  author = {Gon{\c{c}}alves, Esmeralda and Mendes-Lopes, Nazar{\'e} and Silva, Filipa},
  title = {Infinitely divisible distributions in integer-valued {GARCH} models},
  journal = {Journal of Time Series Analysis},
  year = {2015},
  volume = {36},
  number = {4},
  pages = {503--527},
  doi = {10.1111/jtsa.12112}
}

@article{HorstXu2026,
  author = {Horst, Ulrich and Xu, Wei},
  title = {Functional limit theorems for {Hawkes} processes},
  journal = {Probability Theory and Related Fields},
  year = {2026},
  volume = {194},
  pages = {917--996},
  doi = {10.1007/s00440-024-01348-3}
}

@article{HuangKhabou2023,
  author  = {Huang, Lorick and Khabou, Mahmoud},
  title   = {Nonlinear {Poisson} autoregression and nonlinear {Hawkes} processes},
  journal = {Stochastic Processes and their Applications},
  year    = {2023},
  volume  = {161},
  pages   = {201--241},
  doi     = {10.1016/j.spa.2023.03.015}
}

@article{KhabouCoutin2026,
  author  = {Khabou, Mahmoud and Coutin, Laure},
  title   = {The functional discrete-time approximation of marked {Hawkes} risk processes},
  journal = {Advances in Applied Probability},
  year    = {2026},
  volume  = {58},
  number  = {3},
  pages   = {1276--1317},
  doi     = {10.1017/apr.2025.10049}
}

@article{KirchnerTorrisi2026,
  author  = {Kirchner, Matthias and Torrisi, Giovanni Luca},
  title   = {Nonlinear marked {Poisson} autoregression: Stability and rate of convergence to equilibrium},
  journal = {Journal of Theoretical Probability},
  year    = {2026},
  volume  = {39},
  pages   = {18},
  doi     = {10.1007/s10959-025-01475-0}
}

@article{Neumann2011,
  author = {Neumann, Michael H.},
  title = {Absolute regularity and ergodicity of {Poisson} count processes},
  journal = {Bernoulli},
  year = {2011},
  volume = {17},
  number = {4},
  pages = {1268--1284},
  doi = {10.3150/10-BEJ313}
}

@book{RassoulAghaSeppalainen2015,
  author    = {Rassoul-Agha, Firas and Sepp{\"a}l{\"a}inen, Timo},
  title     = {A Course on Large Deviations with an Introduction to {Gibbs} Measures},
  series    = {Graduate Studies in Mathematics},
  volume    = {162},
  publisher = {American Mathematical Society},
  address   = {Providence, RI},
  year      = {2015},
  doi       = {10.1090/gsm/162}
}

@article{SarmaSelvamuthu2026,
  author  = {Sarma, Utpal Jyoti Deba and Selvamuthu, Dharmaraja},
  title   = {Asymptotic analysis of discrete-time {Hawkes} process},
  journal = {Journal of Mathematical Analysis and Applications},
  year    = {2026},
  volume  = {556},
  number  = {1, part 3},
  pages   = {130197},
  doi     = {10.1016/j.jmaa.2025.130197}
}

@article{Seol2015,
  author  = {Seol, Youngsoo},
  title   = {Limit theorems for discrete {Hawkes} processes},
  journal = {Statistics \& Probability Letters},
  year    = {2015},
  volume  = {99},
  pages   = {223--229},
  doi     = {10.1016/j.spl.2015.01.023}
}

@article{VolnyWang2014,
  author  = {Voln{\'y}, Dalibor and Wang, Yizao},
  title   = {An invariance principle for stationary random fields under {Hannan}'s condition},
  journal = {Stochastic Processes and their Applications},
  year    = {2014},
  volume  = {124},
  number  = {12},
  pages   = {4012--4029},
  doi     = {10.1016/j.spa.2014.07.015}
}

@article{Wang2022,
  author  = {Wang, Haixu},
  title   = {Limit theorems for a discrete-time marked {Hawkes} process},
  journal = {Statistics \& Probability Letters},
  year    = {2022},
  volume  = {184},
  pages   = {109368},
  doi     = {10.1016/j.spl.2022.109368}
}

@article{Wang2023,
  author  = {Wang, Haixu},
  title   = {Large and moderate deviations for a discrete-time marked {Hawkes} process},
  journal = {Communications in Statistics -- Theory and Methods},
  year    = {2023},
  volume  = {52},
  number  = {17},
  pages   = {6037--6062},
  doi     = {10.1080/03610926.2021.2024236}
}

@article{WangHe2026,
  author  = {Wang, Yingli and He, Ping},
  title   = {Precise deviations for discrete marked {Hawkes} processes},
  journal = {Communications in Statistics -- Theory and Methods},
  year    = {2026},
  volume  = {55},
  number  = {15},
  pages   = {5040--5061},
  doi     = {10.1080/03610926.2026.2628050}
}

@misc{WangZhu2026,
  author       = {Wang, Yingli and Zhu, Lingjiong},
  title        = {Moderate deviations for nonlinear {Hawkes} processes},
  howpublished = {arXiv preprint \href{https://arxiv.org/abs/2609.10203}{arXiv:2609.10203}},
  year         = {2026},
  doi          = {10.48550/arXiv.2609.10203}
}

@article{Whitt2007,
  author  = {Whitt, Ward},
  title   = {Proofs of the martingale {FCLT}},
  journal = {Probability Surveys},
  year    = {2007},
  volume  = {4},
  pages   = {268--302},
  doi     = {10.1214/07-PS122}
}

@article{Wu2005,
  author  = {Wu, Wei Biao},
  title   = {Nonlinear system theory: Another look at dependence},
  journal = {Proceedings of the National Academy of Sciences},
  year    = {2005},
  volume  = {102},
  number  = {40},
  pages   = {14150--14154},
  doi     = {10.1073/pnas.0506715102}
}

@article{Zhu2013,
  author  = {Zhu, Lingjiong},
  title   = {Central limit theorem for nonlinear {Hawkes} processes},
  journal = {Journal of Applied Probability},
  year    = {2013},
  volume  = {50},
  number  = {3},
  pages   = {760--771},
  doi     = {10.1239/jap/1378401234}
}

@article{Zhu2014,
  author  = {Zhu, Lingjiong},
  title   = {Process-level large deviations for nonlinear {Hawkes} point processes},
  journal = {Annales de l'Institut Henri Poincar{\'e}, Probabilit{\'e}s et Statistiques},
  year    = {2014},
  volume  = {50},
  number  = {3},
  pages   = {845--871},
  doi     = {10.1214/12-AIHP532}
}

@article{Hawkes1971,
  author = {Hawkes, Alan G.},
  title = {Spectra of some self-exciting and mutually exciting point processes},
  journal = {Biometrika},
  year = {1971},
  volume = {58},
  number = {1},
  pages = {83--90},
  doi = {10.1093/biomet/58.1.83}
}

@article{BordenaveTorrisi2007,
  author = {Bordenave, Charles and Torrisi, Giovanni Luca},
  title = {Large deviations of {Poisson} cluster processes},
  journal = {Stochastic Models},
  year = {2007},
  volume = {23},
  number = {4},
  pages = {593--625},
  doi = {10.1080/15326340701645959}
}

@article{Zhu2013Moderate,
  author = {Zhu, Lingjiong},
  title = {Moderate deviations for {Hawkes} processes},
  journal = {Statistics \& Probability Letters},
  year = {2013},
  volume = {83},
  number = {3},
  pages = {885--890},
  doi = {10.1016/j.spl.2012.12.011}
}

@article{KarabashZhu2015,
  author = {Karabash, Dmytro and Zhu, Lingjiong},
  title = {Limit theorems for marked {Hawkes} processes with application to a risk model},
  journal = {Stochastic Models},
  year = {2015},
  volume = {31},
  number = {3},
  pages = {433--451},
  doi = {10.1080/15326349.2015.1024868}
}

@article{Yao2018,
  author = {Yao, Nian},
  title = {Moderate deviations for multivariate {Hawkes} processes},
  journal = {Statistics \& Probability Letters},
  year = {2018},
  volume = {140},
  pages = {71--76},
  doi = {10.1016/j.spl.2018.04.023}
}

@article{Zhu2015Markovian,
  author = {Zhu, Lingjiong},
  title = {Large deviations for {Markovian} nonlinear {Hawkes} processes},
  journal = {Annals of Applied Probability},
  year = {2015},
  volume = {25},
  number = {2},
  pages = {548--581},
  doi = {10.1214/14-AAP1003}
}

@article{Karim2025,
  author  = {Karim, Raviar S. and Laeven, Roger J. A. and Mandjes, Michel},
  title   = {Compound multivariate {H}awkes processes: Large deviations and rare event simulation},
  journal = {Bernoulli},
  year    = {2025},
  volume  = {31},
  number={4},
  pages   = {3113-3138}
}

@article{BacryEtAl2013,
  author  = {Bacry, Emmanuel and Delattre, Sylvain and Hoffmann, Marc and Muzy, Jean-Fran{\c{c}}ois},
  title   = {Some limit theorems for {Hawkes} processes and application to financial statistics},
  journal = {Stochastic Processes and their Applications},
  year    = {2013},
  volume  = {123},
  number  = {7},
  pages   = {2475--2499},
  doi     = {10.1016/j.spa.2013.04.007}
}

@article{Ogata1988,
  author  = {Ogata, Yosihiko},
  title   = {Statistical models for earthquake occurrences and residual analysis for point processes},
  journal = {Journal of the American Statistical Association},
  year    = {1988},
  volume  = {83},
  number  = {401},
  pages   = {9--27},
  doi     = {10.1080/01621459.1988.10478560}
}

@article{KruminEtAl2010,
  author  = {Krumin, Michael and Reutsky, Inna and Shoham, Shy},
  title   = {Correlation-based analysis and generation of multiple spike trains using {Hawkes} models with an exogenous input},
  journal = {Frontiers in Computational Neuroscience},
  year    = {2010},
  volume  = {4},
  pages   = {147},
  doi     = {10.3389/fncom.2010.00147}
}
\endgroup

\end{document}